%% file: iclr2027_conference.tex
\documentclass{article} 
\usepackage{iclr2027_conference,times}

\input{math_commands.tex}

\usepackage{hyperref}
\usepackage{url}
\usepackage{amsthm}
\newtheorem{proposition}{Proposition}
\usepackage{booktabs}
\usepackage{graphicx}
\usepackage{xcolor}
\usepackage{tikz}
\usepackage{algpseudocode}
\usetikzlibrary{arrows.meta, positioning, calc}

\title{Learning to compile relaxed decision diagrams by optimizing the bound}

\author{Abdelouahed Ben~Mhamed\thanks{Corresponding author.} \\
AI Movement, University Mohammed VI Polytechnic \\
Rabat, Morocco \\
\texttt{abdelouahed.benmhamed@um6p.ma}
\And
Hanane AJAOUD \\
AI Movement, University Mohammed VI Polytechnic \\
Rabat, Morocco \\
\texttt{hanane.ajaoud@um6p.ma}
\AND
Assia Kamal-Idrissi \\
AI Movement, University Mohammed VI Polytechnic \\
Rabat, Morocco \\
\texttt{assia.kamal-idrissi@um6p.ma}
\AND
Amal El~Fallah-Seghrouchni \\
Sorbonne University, LIP6, CNRS UMR 7606 \\
Paris, France \\
\texttt{amal.elfallah-seghrouchni@um6p.ma}
}

\newcounter{algorithm}

\iclrfinalcopy   

\begin{document}

\maketitle
\lhead{Preprint}   

\begin{abstract}
Relaxed decision diagrams certify lower bounds for discrete optimization by merging states under a per-layer width cap. Bound quality depends on which states remain separate, a decision made by hand-designed ranking rules. We study learning this ranking for the traveling salesman problem with a drone. The natural approach ranks states by accumulated cost plus a cost-to-go predicted by a model fitted to backward values from a wider relaxed diagram. We show these targets are systematically biased: a relaxed node inherits the most optimistic completion of every state it represents, so its value reflects the relaxation beneath the node rather than the quality of the state, and more data of the same kind does not remove the bias. Exact targets do not close the gap either: a policy of the same form, trained directly on the bound, beats exact-target imitation by $1.88$ and $3.27$ points at the size where exact targets are computable and at a larger one. We therefore discard targets and optimize a $22$-parameter ranking policy against the bound compilation produces, which needs no solved instances and preserves validity for every policy. Averaged over optimizer seeds, it improves over the model fitted to relaxed targets by $4.4$--$5.8$ gap points and over the hand-designed $f{+}h$ rule it corrects by $6.1$--$8.8$, on at least $99$ of $100$ test instances in every configuration from $15$ to $25$ customers, and by $11.8$--$15.7$ over root distance. A model-free self-guided baseline needs about three times the arcs to match it. Frozen and applied to an independently defined distribution, it is not overtaken by root distance at five times its arcs in three of four configurations.
\end{abstract}

\section{Introduction}
\label{sec:intro}

Relaxed decision diagrams (DDs) make intractable dynamic programs tractable by capping the number of nodes per layer and merging the excess. A merged node takes the most permissive value of each state component over its members, ensuring that the shortest path remains a valid lower bound. The tightness of this bound depends on which states remain separate. A hand-designed rule makes this choice, and the standard one keeps the states of lowest accumulated cost, ignoring the cost still to be paid. Adding a coarse cost-to-go estimate to the ranking, the hand-designed $f{+}h$ rule we call \emph{round~$0$}, produces substantially tighter bounds. This paper investigates, on the traveling salesman problem with a drone (TSP-D), how that estimate should be obtained.

\paragraph{Imitating a cost-to-go introduces a systematic bias.} A natural source of training targets is a wider diagram. We compile it once, compute backward values, and train a model to predict them. However, a relaxed node represents multiple exact states, and its backward value reflects the most optimistic completion allowed by the relaxation. This value can be low because of state merging rather than a favorable continuation. A model fitted to such targets therefore inherits the bias. Increasing the training set seventeen-fold improves the imitation baseline by only about $0.75$ points.

Two experiments show that the problem persists without relaxation and without a model. Exact values aggregated by minimum, computable at $8$ customers, land within a third of a point of round~$0$ at $8$ and $15$ customers. Querying a wider diagram's per-state values during compilation, without charging for that diagram, is $9.24$ points worse on all $100$ instances than the same values collapsed into one entry per layer and pair of vehicle positions (Section~\ref{sec:bias}).

\paragraph{Training directly on the bound.}
We retain the policy class and remove the targets. A $22$-parameter linear policy, the class used for imitation, is trained to minimize the gap of the relaxed diagrams it produces. A derivative-free search scores each candidate by compiling every training instance. We call the result the \emph{learned policy}. This signal needs neither solved instances nor the exact cost-to-go, so training is not limited to sizes where that cost-to-go is computable. The frozen policy then applies unchanged to other sizes and distributions.

\paragraph{Contributions.}
(i)~We identify a mechanism by which imitating cost-to-go values from relaxed diagrams produces poor rankings. It separates three distortions: relaxation, minimum aggregation and multiplier mismatch (Section~\ref{sec:bias}).
(ii)~A registered control shows that relaxation alone does not explain why imitation falls short. The learned policy beats imitation of \emph{exact} cost-to-go by $1.88$ points at $8$ customers and $3.27$ at $15$, on $88$ and $99$ of $100$ instances (Section~\ref{sec:ablation-class}).
(iii)~We train the policy against the compiled bound, with no targets and no solved instances. As seed means, it beats imitation of relaxed targets (ridge) by $4.4$--$5.8$ points and round~$0$ by $6.1$--$8.8$, on at least $99$ of $100$ test instances in every configuration from $15$ to $25$ customers. At $30$ and $40$ customers it still beats round~$0$ by $8.06$ and $8.14$, while its margin over ridge narrows to $2.66$ and $2.59$ ($40$ customers: $30$ instances). The policy beats root distance by $11.8$--$15.7$ in all five configurations of the main grid (Sections~\ref{sec:direct} and~\ref{sec:exp-direct}).
(iv)~The training signal, not model capacity, drives the result. A perceptron with seventeen times the parameters and a per-state policy both land within $0.35$ points of the linear policy (Section~\ref{sec:ablation-class}). The allocation mechanism of Section~\ref{sec:ranking-fh} predicts the per-state result, since per-state information can act only inside a bucket.
(v)~A cost-controlled protocol. Rules run at different widths are compared at equal cost in compiled arcs, with every auxiliary compilation charged. Development, training and test seeds are disjoint, a check confirms that every reported result appears exactly once, and the code is released (Section~\ref{sec:exp-setup}, Appendix~\ref{app:repro}).

The mechanism of contribution~(i) is not specific to TSP-D. Wherever an imitation target is a by-product of a relaxation, the target inherits that relaxation's compromises. A target defined as a minimum over a merged group is bounded by the group's most optimistic member, not by the state being scored (Appendix~\ref{app:scope} states which conclusions need which assumption). TSP-D is the setting where we can measure this effect exactly.

\section{Background and related work}
\label{sec:background}

\subsection{The traveling salesman problem with a drone}
\label{sec:bg-tspd}

In the TSP-D \citep{murray2015flying,agatz2018optimization}, a truck carrying a drone must serve all $m$ customers. The drone may launch from the truck, serve one customer and rejoin the truck later. Whichever vehicle arrives first waits for the other, and the objective is the makespan. Exact methods reach roughly $39$ customers \citep{roberti2021exact}. Beyond that size, a lower bound is what certifies the quality of a heuristic solution.

A state is $(\mathrm{served},i_c,i_t,\tau)$, where $\mathrm{served}$ is the set of customers visited, $i_c$ the node where truck and drone were last together, $i_t$ the truck's position and $\tau$ the elapsed desynchronization. Merging intersects $\mathrm{served}$, takes the maximum $\tau$ and unions the rendezvous points. Each operation moves in the optimistic direction, so the shortest path remains a valid bound. We allow the truck to revisit a served customer solely to collect the drone. A merged state must then track valid rendezvous points, and Appendix~\ref{app:defects} describes two defects this caused and the property tests that guard against them.

\subsection{Relaxed decision diagrams, and what a width cap decides}
\label{sec:bg-dd}

A decision diagram represents the solution space as a layered directed acyclic graph. Its root-to-terminal paths are the feasible solutions and its arcs carry decision costs, so the cheapest path is the optimum. The exact diagram is intractable. Relaxed compilation caps each layer at width $W$ and combines excess states with a merge operator that takes the most permissive value of each state component. The merged node then represents a superset of its members' behavior, so the shortest path can only decrease. Our compilation follows \citet{bergman2016decision,bergman2016discrete}. \citet{tang2024dual} derive DD route relaxations for the TSP-D.
\label{sec:bg-merge}
At fixed width, two decisions govern bound quality. The first is which states are eligible to merge, which our relaxation fixes by the $(i_c,i_t)$ bucket. The second is which candidates across the layer are kept as exact nodes, that is, how the spare width is shared among buckets (Section~\ref{sec:ranking-fh}). This paper concerns the second decision. The standard rule, \emph{root distance}, keeps the states of smallest accumulated cost. Merge quality has been studied and learned \citep{frohner2019merging,frohner2019towards}, and states have been clustered before merging \citep{nafar2024using}. The ranking that decides which states survive the cap in a relaxed diagram has not been learned. It runs once per over-full layer, so it must be cheap relative to the compilation.

\subsection{Learning inside exact solvers}
\label{sec:bg-related}

Reinforcement learning has selected variable orderings for DDs \citep{cappart2019improving,cappart2022improving}, and node selection for restricted DDs has been learned from exact Pareto frontiers \citep{patel2026heuristic}. None of these works learns a cost-to-go that steers merging under a fixed width. Training against a bound rather than labels is established for Lagrangian multipliers \citep{demelas2024predicting,parjadis2023learning}. Differentiable surrogates for combinatorial solvers \citep{berthet2020learning,pogancic2020differentiation,elmachtoub2022smart,mandi2024decision} would need a smoothed selection operator here, so we instead search over the policy's weights using only the bound each compilation returns (Section~\ref{sec:direct-search}). Route-relaxation memory such as ng-routes \citep{baldacci2011new} refines the state space rather than the ranking. Section~\ref{sec:exp-published} reports ng-route memory combined with our rule. Appendix~\ref{app:related} expands these threads.

\section{Ranking states under a compilation budget}
\label{sec:ranking}

\subsection{The decision, and scoring it by \texorpdfstring{$f{+}h$}{f+h}}
\label{sec:ranking-decision}
\label{sec:ranking-fh}

Let $L_k$ be the states generated at layer $k$ before merging. The compiler first partitions $L_k$ into buckets by $(i_c,i_t)$, the two vehicle positions. Only states in the same bucket may merge, so a layer keeps at least one node per non-empty bucket. With $n_k$ non-empty buckets, the cap is therefore $\max(W,n_k)$. In every configuration we report except ng-route memory (Section~\ref{sec:exp-published}), $W$ lies above the bucket floor $(m+1)^2$, so the cap is $W$. Each non-empty bucket is charged one node up front, for the merged node its remainder will form. One global rule allocates the other $W-n_k$ nodes (Algorithm~\ref{alg:alloc}). The rule scans the candidates of the whole layer in increasing score and keeps each one as its own exact node while the width permits. The last member of a bucket not yet kept exact costs nothing, because it takes the node its bucket reserved. Each bucket's remainder collapses into its own reserved node, never into another bucket's, and the layer has exactly $\max(W,n_k)$ nodes. The standard score is the root distance $f(s)$, the cheapest path cost from the root to $s$, which accounts only for cost already paid. We rank instead by
\begin{equation}
  \label{eq:fplush}
  \mathrm{score}(s) \;=\; f_\lambda(s) \;+\; h(k, i_c(s), i_t(s)),
\end{equation}
where $f_\lambda$ is the root distance in Lagrangian reduced costs under multipliers $\lambda$, and $h$ estimates the cost-to-go. We call this rule $f{+}h$. It has the form of the A$^{*}$ evaluation function but plays a different role, as Section~\ref{sec:ranking-validity} explains. We index $h$ by $(k,i_c,i_t)$, one entry per bucket, so $h$ is a table of $O(m^3)$ entries, built once per compilation and read once per candidate. The table deliberately excludes the served set, for the reason Section~\ref{sec:bias} gives. Because $h$ is constant inside a bucket, it enters only through the allocation. Lowering a bucket's entry of $h$ wins it more exact nodes, and raising it gives them away. Consider two buckets of three states with costs $\{4,6,9\}$ and $\{5,7,8\}$ at $W=4$. With equal $h$, each bucket keeps its cheapest state exact and merges the other two. Lowering one bucket's $h$ by $10$ keeps its three states exact and merges the other bucket whole. The layer has four nodes either way, and no bucket's members are reordered.

\par\noindent
\begin{minipage}{\linewidth}
\small
\refstepcounter{algorithm}\label{alg:alloc}%
\textbf{Algorithm~\thealgorithm.}
Width allocation at layer $k$.

\vspace{1pt}
\begin{algorithmic}[1]
\Require Candidates $L_k$, scores $\mathrm{score}(s)$,
         buckets $b(s)$, width $W$
\State $n_k \gets |\{b(s):s\in L_k\}|$;
       $B \gets \max(W,n_k)$
\State $\mathit{used} \gets n_k$;
       $E \gets \emptyset$
\For{$s\in L_k$ in increasing $\mathrm{score}(s)$}
    \State $c \gets 0$ if $s$ is the last member of $b(s)$ not in $E$, else $1$
    \If{$\mathit{used}+c>B$}
        \State \textbf{break}
    \EndIf
    \State $E\gets E\cup\{s\}$;
           $\mathit{used}\gets\mathit{used}+c$
\EndFor
\State Keep states in $E$ exact; merge the remaining
       states within each bucket
\end{algorithmic}
\end{minipage}
\par

Each entry of the table $h$ is a linear map over $22$ features of the bucket and the instance (Appendix~\ref{app:features}). Time-valued features are divided by $L$, the median positive entry of the instance's truck travel-time matrix, so that a policy trained at one size applies at another. With features $\phi(k,i_c,i_t)\in\mathbb{R}^{22}$ and parameters $\theta\in\mathbb{R}^{22}$,
\begin{equation}
\label{eq:policy}
h_\theta(k, i_c, i_t) \;=\; h_0(k, i_c, i_t) \;+\; L \cdot \theta^{\top} \phi(k, i_c, i_t),
\end{equation}
where $h_0$ is the coarse cost-to-go from the backward pass of a width-one diagram. The policy predicts a correction to $h_0$, so $\theta=0$ recovers round~$0$, the starting point of the self-guided loop of Section~\ref{sec:exp-baselines}, and a policy that learns nothing falls back to it. Every method that uses $h_0$ is charged its cost. We keep reduced costs for consistency with $h_0$, though they bring no measured benefit to the ranking (Appendix~\ref{app:negative}).

\subsection{What \texorpdfstring{$f{+}h$}{f+h} does and does not guarantee}
\label{sec:ranking-validity}

\begin{proposition}
\label{prop:validity}
Let $\mathcal{D}_h$ be the diagram compiled by the procedure of Section~\ref{sec:bg-dd} with candidate states scored by \eqref{eq:fplush} for an arbitrary function $h$. Then the shortest root-to-terminal path in $\mathcal{D}_h$ is a lower bound on the optimum, for every $h$.
\end{proposition}

The score enters the compiler only when it chooses which candidate states to keep as exact nodes (Algorithm~\ref{alg:alloc}). It changes neither arc costs nor the merge operator, and any partition into exact nodes and per-bucket merge blocks is a relaxation (Appendix~\ref{app:proof}). Unlike an inadmissible A$^{*}$ heuristic, which invalidates optimality \citep{futuhi2026learning}, an inaccurate $h$ weakens the bound but cannot invalidate it. It may be trained by any procedure, even one that never sees a feasible solution.

Validity does not buy quality. Multiplicative noise of $10\%$ on the coarse $h_0$ removes $3.5$ of its $5.65$-point gain over root distance, and $30\%$ noise is worse than no cost-to-go. Dropping the dependence on $i_c$ keeps only $1.63$ points (Appendix~\ref{app:ablation}). The estimate must therefore be fine-grained, and the ordering it induces must be free of systematic error. Section~\ref{sec:bias} shows that the imitation target carries such systematic error. Bound quality is also not monotone in width or in merge-key granularity, because partitions at different granularities are not nested (Appendix~\ref{app:monotone}). Every comparison in Section~\ref{sec:experiments} is therefore made at matched arcs, not matched width.

\section{Why imitating a relaxed cost-to-go fails}
\label{sec:bias}

The natural source of $h$ is a wider diagram: compile it, run the backward pass and use the node values as targets. We show that these targets are poorly suited to ranking, and we separate three distortions. First, relaxed backward values are systematically optimistic. Second, aggregating a bucket by minimum reproduces the same effect even from exact values. Third, the source diagram's multipliers differ from those used at inference. Table~\ref{tab:exact-control} provides the evidence for all three. It trains one linear policy on each signal at $m=8$, the largest size at which the exact cost-to-go is computable. Each policy is evaluated at $m=8$ and $m=15$, with instances, features and policy class fixed.

\begin{table}[t]
\centering
\caption{Effect of the training signal on bound quality.
Mean gap (\%) on test instances; lower is better.}
\label{tab:exact-control}
\footnotesize
\setlength{\tabcolsep}{6pt}
\renewcommand{\arraystretch}{1.0}

\begin{tabular}{@{}lccrr@{}}
\toprule
Training signal & Aggregation & Multipliers
& $m=8$ & $m=15$ \\
\midrule
None (round~$0$, coarse $h_0$)
& -- & -- & 12.44 & 16.42 \\
\addlinespace[2pt]
Exact cost-to-go
& Min & -- & 12.15 & 16.46 \\
& Mean & -- & 11.07 & 14.47 \\
\addlinespace[2pt]
Relaxed cost-to-go: width $2W$, 2 self-guided rounds
& Min & Own & 11.62 & 15.20 \\
& Min & Eval. & 11.43 & 15.26 \\
& Mean & Own & 11.95 & 15.44 \\
\addlinespace[2pt]
Relaxed cost-to-go: width $8W$, 8 self-guided rounds
& Min & Own & 12.60 & 16.75 \\
& Min & Eval. & 10.99 & 14.45 \\
& Mean & Own & 15.06 & 19.12 \\
\midrule
\textbf{Bound} (learned policy, no target)
& -- & -- & $\mathbf{9.18}$ & $\mathbf{11.20}$ \\
\bottomrule
\end{tabular}

\vspace{2pt}
\begin{minipage}{\linewidth}
\raggedright
\scriptsize
\textit{Notes.}
All policies use the same features and linear
class, trained at $m=8$ and evaluated on 100 test
instances per size.
The learned policy averages five optimizer seeds.
$W$ denotes the operating width (128 at $m=8$,
1024 at $m=15$).
Min/Mean: aggregation of state-level values.
Own: source diagram's re-optimized multipliers;
Eval.: width-one multipliers used at inference.
\end{minipage}
\end{table}

\subsection{Values from a relaxed diagram are systematically optimistic}
\label{sec:bias-relaxation}

\begin{figure}[t]
\centering
\includegraphics[width=0.9\textwidth]{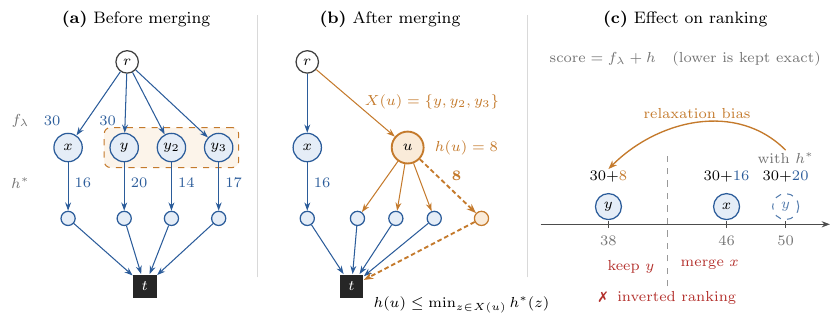}
\caption{Why a relaxed backward value misranks. \captiona~Two candidates with equal
accumulated cost $f_\lambda=30$: $x$, which will survive alone, and $y$, which sits in a
group with $y_2$ and $y_3$. Their true cost-to-go is $h^{*}(x)=16$ against $h^{*}(y)=20$,
so $x$ is the better state. \captionb~Merging the group into $u$ takes the most permissive
value of every component, so $u$ admits completions no member had (dashed) and its backward
value $h(u)=8$ falls below even the smallest $h^{*}$ in the group, which is
Equation~\ref{eq:bias}. \captionc~Ranking by $f_\lambda+h$ scores $y$ at $38$ and $x$ at
$46$, so $y$ is kept separate and $x$ is merged, although $y$'s true score is $50$. The
target is low because merging happened, not because the state has a good continuation, and
the ordering inverts. Nothing in the argument uses relaxation: the same picture describes
exact values aggregated into a table entry by minimum. Values are illustrative.}
\label{fig:bias}
\end{figure}

Let $u$ be a relaxed node and $X(u)$ the set of exact states it represents. The backward value $h(u)$ is the cheapest completion from $u$. Merging takes the most permissive value of each state component, so every completion available to any $x\in X(u)$ is available from $u$ at no greater cost. Hence
\begin{equation}
\label{eq:bias}
h(u) \le \min_{x \in X(u)} h^{*}(x),
\end{equation}
where $h^{*}$ is the exact cost-to-go. The inequality makes the bound valid. For ranking, the right-hand side is the problem. It is a minimum over a group whose membership the merging procedure decided, not the value of the state being scored. Merging further states into $u$ can only lower $h(u)$, for a reason unrelated to whether those states were worth keeping. The inequality fixes the direction of the bias $\min_{x\in X(u)} h^{*}(x) - h(u)$, not its magnitude. We measure the magnitude at $m=8$, where the exact table exists. A node's bias is governed by how much relaxation lies below it, not by the number of states it absorbs. Exact singleton nodes in early layers carry the largest bias of all, and at fixed depth the bias correlates negatively with group size (Appendix~\ref{app:biasmeasure}). Figure~\ref{fig:bias} illustrates the mechanism on one group: merging lowers $u$'s value below every member's exact cost-to-go, so two candidates with equal accumulated cost swap order for reasons unrelated to their own completions. A fitted model reproduces this pattern because the error is systematic, so more data of the same kind does not remove it (Section~\ref{sec:exp-baselines}).

\subsection{Aggregating a bucket by its minimum}
\label{sec:bias-aggregation}

The same structure arises without relaxation. The policy of Section~\ref{sec:ranking-fh} reads $h$ from a table indexed by $(k,i_c,i_t)$, so state-level values must be aggregated into one entry per bucket. If the aggregate is a minimum, \eqref{eq:bias} holds with $X(u)$ replaced by the bucket, even when every $h^{*}(x)$ is exact. Table~\ref{tab:exact-control} isolates this effect. The policy fitted to exact values aggregated by minimum reaches $12.15\%$ at $m=8$ and $16.46\%$ at $m=15$. The latter is marginally worse than round~$0$'s $16.42\%$. Changing only the aggregate to the mean, with the values held fixed, moves the policy to $11.07\%$ and $14.47\%$.

\subsection{Multiplier mismatch between fitting and inference}
\label{sec:bias-multipliers}

Backward values from a wider diagram use its re-optimized
multipliers, whereas at inference states are ranked using the
width-one multipliers underlying $h_0$. For the $2W$ source
at two self-guided rounds, the relaxed signals Min/Own and Min/Eval.\ differ by
only $0.06$ points at $m=15$ ($15.20\%$ versus $15.26\%$)
and $0.19$ at $m=8$. For the $8W$ source at eight self-guided rounds,
the difference grows substantially. At $m=15$, Min/Own
degrades from $15.20\%$ to $16.75\%$, while Min/Eval.\
improves from $15.26\%$ to $14.45\%$. Their difference
reaches $2.30$ points at $m=15$ and $1.61$ at $m=8$.
Both source strength and multiplier mismatch change
between $2W$ and $8W$. The stronger source performs worse
under its own multipliers but better under the inference multipliers,
indicating that the growing discrepancy is associated with
multiplier mismatch rather than relaxation bias
(Section~\ref{sec:bias-relaxation}).
Using the inference multipliers requires no additional
training but remains inferior to training on the bound:
the best relaxed signal, Min/Eval.\ at $8W$, achieves
$14.45\%$ against $11.20\%$ for the learned policy.
The distortions also interact. Mean/Own degrades from
$15.44\%$ to $19.12\%$ with the stronger source, suggesting
that mean aggregation reduces min-aggregation bias without
eliminating the effect of multiplier mismatch.

\subsection{A per-state oracle does not help either}
\label{sec:bias-oracle}

A remaining hypothesis is that the table's indexing,
rather than its values, limits performance. We test
this by removing the model and querying per-state
values from a $2W$ diagram directly during compilation.
We consider three lookup rules and exclude the cost
of building the source diagram, giving the oracle
access to more detailed information than any fitted
model. All three rules weaken the bound on every
instance. At $m=10$, where the oracle is affordable
at the main width of $1024$, the wide diagram's
$(k,i_c,i_t)$ \emph{table} achieves a $2.42\%$
mean gap, compared with $4.90\%$ for round~$0$. Exact-match and containing-node lookups
of its per-state values instead yield $11.66\%$
and $11.60\%$, respectively. Their paired gaps
are $9.24$ and $9.18$ points worse than the wide
table. Lookup after self-guided refinement yields
$11.76\%$, or $6.86$ points behind round~$0$, from which it starts. The wide diagram
contains useful information, but direct per-state
lookup fails to exploit it (Appendix~\ref{app:oracle}
reports intervals and the compiler control).

\section{Training on the bound}
\label{sec:direct}

\subsection{The objective and the policy class}
\label{sec:direct-objective}

Let $\mathcal{I}$ be a set of training instances, and let $\mathrm{gap}(\theta, I)$ be the relative gap obtained by compiling instance $I$ at the operating width with $h_\theta$. We minimize
\begin{equation}
  \label{eq:objective}
  \mathcal{L}(\theta) \;=\; \frac{1}{|\mathcal{I}|} \sum_{I \in \mathcal{I}} \mathrm{gap}(\theta, I).
\end{equation}
There are no targets. Evaluating $\mathcal{L}$ costs one compilation per instance, the operation performed at deployment, and needs no solved instance. By Proposition~\ref{prop:validity}, every $\theta$ the search visits yields a valid bound. The imitation pipeline differs only in what $\theta$ is fitted to (Appendix~\ref{app:pipeline}).

\label{sec:direct-class}
The policy is Equation~\ref{eq:policy}, a linear correction to $h_0$ over the $22$ features of Appendix~\ref{app:features}. The features describe the bucket and the instance, and include $h_0$ itself. Bucket features cover depth, the distances among $i_c$, $i_t$ and the depot, and the isolation and Lagrangian price of each position. The linear class is deliberate, because the claim concerns the signal. Section~\ref{sec:ablation-class} finds no material gain from a $385$-parameter perceptron or a $30$-parameter per-state policy.

\subsection{The search, and what training and inference cost}
\label{sec:direct-search}

Compilation has discrete selection steps, so $\mathcal{L}$ has no useful gradient. Differentiable surrogates \citep{berthet2020learning,pogancic2020differentiation} need a smoothed selection operator, and at $22$ parameters a derivative-free method suffices. We use a $(1+1)$ evolution strategy. It proposes a Gaussian perturbation of the incumbent and accepts it if the pooled gap improves. The step size adapts by the one-fifth rule, with a floor and re-inflation after repeated rejections. The plain rule drove the step to $10^{-4}$ within sixty steps and stalled. By default, search starts at the fitted ridge weights, so it cannot return something worse than imitation on the training set. Section~\ref{sec:exp-robust} shows that the results do not depend on these settings.

\label{sec:direct-cost}
Each training step compiles every training instance and runs $200$ subgradient iterations to evaluate its bound, a cost paid once. With eight instances and $120$ steps, training takes about two hours on one core at $m=15$ and thirteen hours at $m=25$, roughly $8$ and $49$ seconds per instance per step. At inference, filling the table is one $O(m^3)\times22$ matrix product, about $0.1$ seconds against a compilation of $21$--$39$ seconds at the largest sizes. The expensive part is the precompute of $h_0$, a $\Theta(m^5)$ width-one backward pass. It costs $0.6$, $2.9$ and $9.2$ million arcs at $m=15$, $20$ and $25$, or $19$, $30$ and $39$ per cent of the arcs charged to an $f{+}h$ compilation. The precompute grows faster than the compilation, so the advantage over root distance narrows with size at matched arcs even as it grows at matched width up to $m=25$ (Section~\ref{sec:limitations}).

\section{Experiments}
\label{sec:experiments}

\subsection{Setup}
\label{sec:exp-setup}

\paragraph{Instances.}
Two families are ours, \emph{uniform} and \emph{single-centre} (Appendix~\ref{app:generators}). The third is the generator of \citet{tang2024dual}. It places locations uniformly on a $1000\times1000$ plane, takes the first as the depot and divides drone times by $\alpha\in\{2,4\}$. We use ten instances per configuration, as in their protocol. Their $m$ counts locations including the depot, so their $m\in\{15,20,25,30\}$ correspond to our $m\in\{14,19,24,29\}$. We do not compare against their published numbers, because their seeds are unavailable and their gaps are measured against a CP~Optimizer incumbent.

\paragraph{Seeds, width, and cost.}
Seeds $0$--$29$ are for development, used for every design choice and never reported. Seeds $100$ and above are for training. Seeds $1000$--$1099$ are for testing, $100$ instances per configuration, each used once. Disjointness is checked before any experiment runs (Appendix~\ref{app:protocol}). The compiler merges only states in the same $(i_c,i_t)$ bucket, so a width cap is satisfiable only when $W\geq(m+1)^2$. We fix one width from the largest size in the main study, $(30+1)^2=961$, hence $W=1024$ for $12$--$30$ customers. Cost is measured in compiled arcs. Every method is charged its auxiliary compilations, including the width-one diagram for $h_0$, and inference time is converted to arcs at the compiler's measured throughput. Seconds and peak memory track arcs with $R^2=0.99$ across methods and sizes, and the learned policy is marginally cheaper per arc than root distance (Appendix~\ref{app:timing}). Rules at different widths are compared at matched arcs by interpolating the cheaper rule along its width ladder. We interpolate only where the target arc count lies between two ladder points, and never extrapolate or clamp.

\paragraph{Upper bound and intervals.}
Gaps are $(\mathrm{UB}-\mathrm{LB})/\mathrm{UB}$, where $\mathrm{UB}$ is the best of eight constructions, cached per instance. Its slack, the distance to the optimum, is measured exactly at $m\leq12$, bounded at $m\in\{15,20\}$ and unmeasured at $m\geq25$ (Appendix~\ref{app:ub}). Because every method shares the same $\mathrm{UB}$ on an instance, the slack rescales differences between methods but cannot reorder them on that instance. Intervals are paired $95\%$ bootstraps with $10{,}000$ resamples. For every experiment whose interpretation could depend on its outcome, we registered the reading before running it (Appendix~\ref{app:prereg}).

\subsection{Does the ranking rule matter?}
\label{sec:exp-fh}

Without learning, we compare root distance along its width ladder with round~$0$, interpolated to the same arc count with $h_0$ charged (Table~\ref{tab:fh}, Appendix~\ref{app:supp}). At matched arcs and width $1024$, round~$0$ gains $+4.49$ points at $m=15$ ($95\%$ CI $[+3.87,+5.10]$, $92/100$), $+3.87$ at $m=20$ ($[+3.35,+4.40]$, $90/100$) and $+3.09$ at $m=25$ ($[+2.63,+3.55]$, $92/100$). At matched arcs it falls with $m$, while at equal width it rises: $+5.65$, $+5.75$, $+6.08$. The difference is the $\Theta(m^5)$ precompute against the $\Theta(Wm^3)$ compilation (Section~\ref{sec:direct-cost}).

\subsection{Baselines: self-guided \texorpdfstring{$f{+}h$}{f+h} and imitation}
\label{sec:exp-baselines}

\paragraph{Self-guided $f{+}h$.}
A compilation at width $W$ yields backward values and multipliers that can guide another compilation at the same width. The loop iterates with no model and no data. A ratio criterion we registered for it fired but is unsound, because its reference is not a ceiling (Appendix~\ref{app:negative}). The comparison that stands is cost against accuracy (Table~\ref{tab:selfguided} in Appendix~\ref{app:supp}, and Figure~\ref{fig:frontier}). Unless stated otherwise, results for the learned policy are per-instance means over five optimizer seeds of the policy trained at $m=15$, and single-seed results are labeled.

\paragraph{Imitation of relaxed targets.}
The imitation baseline fits a scalar offset (\emph{const}), ridge or gradient-boosted trees (\emph{gbt}) to backward values from a relaxed diagram of width $2W=2048$, aggregated to $(k,i_c,i_t)$ by minimum. Each gain is measured against round~$0$ on $500$ test instances: uniform $m\in\{12,15,20\}$ and single-centre $m\in\{12,15\}$, $100$ each. \emph{const}, a sanity check, cannot change the ranking and gains $0.00$. On the eight training instances of Table~\ref{tab:protocol}, ridge gains $1.77$ ($[1.67,1.86]$, $487/500$) and gbt $2.03$ ($[1.91,2.15]$, $477/500$). With $140$ instances from both families at $m\in\{12,15\}$, seventeen times as many as the learned policy uses, ridge gains $2.53$ ($[2.42,2.64]$, $498/500$) and gbt $2.71$ ($[2.58,2.84]$, $492/500$). The nonlinear class buys little: gbt beats ridge by $0.26$ and $0.18$ on average, and is $0.56$ worse at uniform $m=20$ with eight instances. Ridge, in the same linear class as the learned policy and within $0.26$ of gbt, is therefore the imitation baseline.

\subsection{Frozen policies across instances, sizes and families}
\label{sec:exp-direct}

Policies are trained on eight uniform instances at $m=15$ or $m=25$ and then frozen. Each is evaluated on the $100$ test instances at $m\in\{15,20,25,30\}$ on uniform and at $m=15$ on single-centre, with five optimizer seeds per configuration. We report the per-instance seed mean and its spread (Table~\ref{tab:transfer}), which adds an $m=40$ row beyond this grid. The registered criterion is a gain of at least $2.0$ points over ridge, with a paired interval excluding zero. It is met in every configuration.

\begin{table}[t]
\centering
\caption{Frozen policies on instances, sizes and families they were not trained on. Mean gap to the upper bound (\%) over $100$ test instances, lower is better. Bold marks the best result in each row.}
\label{tab:transfer}
\vspace{2pt}
\scriptsize
\setlength{\tabcolsep}{3.3pt}
\renewcommand{\arraystretch}{1.10}
\begin{tabular}{@{}lrrrccrr@{}}
\toprule
& \multicolumn{3}{c}{Baselines}
& \multicolumn{2}{c}{Learned (training size)}
& \multicolumn{2}{c}{$m{=}15$ vs.\ ridge} \\
\cmidrule(lr){2-4}
\cmidrule(lr){5-6}
\cmidrule(l){7-8}
Test instances & Root dist. & Round~0 & Ridge & $m=15$ & $m=25$ & Gain [95\% CI] & Wins \\
\midrule
Uniform $m=15$ & 22.07 & 16.42 & 14.68 & \textbf{10.31} (0.48) & 11.14 (1.90) & 4.37 [4.05, 4.69] & 100/100 \\
Uniform $m=20$ & 27.83 & 22.08 & 19.21 & \textbf{13.76} (0.37) & 14.05 (1.29) & 5.45 [5.08, 5.83] & 100/100 \\
Uniform $m=25$ & 33.74 & 27.66 & 23.93 & 18.85 (0.32) & \textbf{18.19} (1.13) & 5.09 [4.66, 5.52] & 99/100 \\
Uniform $m=30$ & 40.60 & 36.31 & 30.91 & 28.25 (0.69) & \textbf{27.93} (2.39) & 2.66 [2.26, 3.06] & 88/100 \\
Single-centre $m=15$ & 29.59 & 21.50 & 19.74 & \textbf{13.94} (1.23) & 15.08 (2.89) & 5.81 [5.42, 6.21] & 100/100 \\
\midrule
Uniform $m=40^{\dagger}$ & 47.06 & 42.48 & 36.93 & 34.34 (0.58) & \textbf{32.02} (0.72) & 2.59 [1.86, 3.22] & 27/30 \\
\midrule
\multicolumn{8}{@{}l}{\textit{Mean arcs, uniform $m=15$ (millions)}} \\
& 2.47 & 3.05 & -- & 2.88 & 2.89 & & \\
\bottomrule
\end{tabular}

\vspace{3pt}
\begin{minipage}{\linewidth}
\raggedright
\scriptsize
\textit{Notes.}
Learned results average five optimizer seeds, and parentheses give the best-to-worst seed spread.
Gain is the paired improvement of the $m{=}15$-trained policy over ridge, with a 95\% confidence interval, and wins count instances with a lower gap.
Every seed completed every configuration.
Gains in the text are paired means computed before rounding, so they can differ by 0.01 from differences of the rounded means.
$^{\dagger}$Width 2048 and 30 instances, as fixed in the protocol, because each compilation requires a 26\,GB precompute. Root distance uses the same width.
\end{minipage}
\vspace{-3pt}
\end{table}

\paragraph{Transfer across size and family.}
Trained at $m=15$ and applied at $m=20$, the policy reaches $13.76\%$ against $22.08\%$ for round~$0$, a gain of $8.32$ points ($95\%$ CI $[7.89,8.76]$, $100/100$). At $m=25$ it reaches $18.85\%$ against $27.66\%$, a gain of $8.82$ ($[8.36,9.28]$, $100/100$). On single-centre, which differs in geometry and depot placement, it reaches $13.94\%$ against $21.50\%$, a gain of $7.56$ ($[7.13,8.03]$, $100/100$). At $m=30$, twice the training size, the seed mean reaches $28.25\%$. It gains $8.06$ over round~$0$ ($[7.60,8.51]$, $100/100$) but only $2.66$ over ridge ($[2.26,3.06]$, $88/100$). At $m=40$, the $m{=}25$-trained seed mean beats ridge by $4.92$ ($[4.16,5.63]$, $30/30$). It also beats root distance at twice the width ($42.24\%$) by $10.22$ ($[8.92,11.51]$, $30/30$), although that baseline's $237$M arcs exceed the policy's $222$M with precompute. The $m{=}15$-trained seed mean beats the same two baselines by $2.59$ ($27/30$) and $7.90$ ($30/30$). The margin over ridge does not narrow monotonically. For the $m{=}25$-trained policy it is $3.54$, $5.16$, $5.75$, $2.97$ and $4.92$ at $m=15$ to $40$. It is smallest at $m=30$, where the spare fraction $(W-n_k)/W$, the share of the width left after one node per bucket, is $6\%$, against $34\%$ at $m=25$ and $18\%$ at $m=40$.

\paragraph{Against self-guided $f{+}h$.}
We match self-guided $f{+}h$ to the seed mean by interpolating between the rounds of Table~\ref{tab:selfguided}. On uniform $m=15$, self-guided $f{+}h$ needs about $8.3$M arcs to match the policy's $2.88$M ($2.9\times$), and on single-centre $8.5$M against $2.92$M ($2.9\times$). On uniform $m=20$, three rounds reach $14.53\%$ after $29.19$M arcs against the policy's $9.31$M ($3.1\times$), and remain $0.8$ points behind (Figure~\ref{fig:frontier}).

\paragraph{Training at \texorpdfstring{$m=25$}{m=25} is noisier, and better only at and above its own size.}
In the five configurations of the main grid, policies trained at $m=25$ supply the best single seed in two and the worst in all five, with two to four times the seed spread. Their seed means lead by $0.66$ at $m=25$, $0.32$ at $m=30$ and $2.32$ at $m=40$. Training at $m=15$ is the method, because $120$ steps buy less at $m=25$ and $m{=}15$ policies transfer upward within $0.7$ points up to $m=30$. For the furthest transfer, the $m=25$ policy is better.

\subsection{Controls: policy class, and exact targets}
\label{sec:ablation-class}

\paragraph{Capacity is not the explanation.}
Holding signal, instances and evaluation fixed, we vary the policy class. \emph{Linear} uses the $22$ table features. \emph{State} adds eight per-state features from the served set and $\tau$ ($30$ parameters). \emph{Perceptron} has two layers with $16$ tanh units over the $22$ table features ($385$ parameters). This is a separate run, with one optimizer seed per class and the same eight training instances. Each class trains for $120$ steps, except the perceptron, which starts from small random weights and gets $240$. On uniform $m=15$, the three classes improve over ridge by $4.53$, $4.87$ and $4.32$ points. The linear result agrees with the $4.37$ of Table~\ref{tab:transfer}. The registered criterion for capacity not binding was the linear class within $1.0$ of the perceptron. It is within $0.21$, and the largest class is the worst. The registered criterion for per-state information being usable under training on the bound was \emph{State} ahead by $2.0$. It gains $0.34$. The perceptron result is confounded with the optimizer, since $385$ parameters make a harder derivative-free search at a fixed step budget. The per-state conclusion therefore rests on the two small classes.

\paragraph{Exact targets do not rescue imitation.}
The exact cost-to-go is computable at $m=8$, where the exact diagram has $595{,}456$ nodes, and exceeds memory at $m=9$ (protocol in Section~\ref{sec:bias}). Exact/Mean is the fairest imitation target that exists and the best exact target, and it is not competitive. It reaches $11.07\%$ against $9.18\%$ at $m=8$, a gap of $1.88$ points ($[1.56,2.22]$, $88/100$). At $m=15$ it reaches $14.47\%$ against $11.20\%$, a gap of $3.27$ points ($[2.98,3.57]$, $99/100$). The registered criterion required at least $1.0$ point with an interval excluding zero, and it is met at both sizes. Exact targets exist only far below the sizes the method is for. This experiment is therefore a control on the objective, not an alternative to it.

\subsection{A distribution from the literature}
\label{sec:exp-published}

\begin{figure}[t]
\centering
\includegraphics[width=0.9\textwidth]{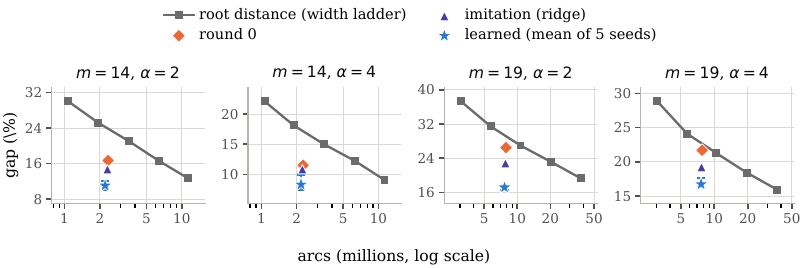}
\caption{The distribution of \citet{tang2024dual}, $10$ instances per configuration, gap against arcs (log). Root distance spans widths $512$--$8192$. The frozen learned policy, averaged over five optimizer seeds, sits below the whole curve in three of four configurations. In the fourth, root distance at width $8192$ passes it by $0.80$ points at about five times the arcs.}
\label{fig:published}
\end{figure}

We evaluate on the generator of \citet{tang2024dual}, reproduced as their Section~8 specifies, at both drone speeds. The five optimizer seeds of the policy trained on our uniform family at $25$ customers are frozen, and $\alpha$ is not among their features (Figure~\ref{fig:published}, with values and paired intervals in Table~\ref{tab:published}).

At matched arcs, the frozen policy's seed mean beats root distance by $13.43$, $9.18$, $12.53$ and $6.26$ points. It beats round~$0$ by $5.65$, $3.21$, $9.30$ and $4.98$, and ridge by $2.52$ to $5.67$. In three of four configurations, root distance does not reach the policy's mean at any width we can compile. At width $8192$, five times the arcs, it still trails by $1.63$, $0.78$ and $2.12$ points, and the first and last of these intervals exclude zero (Table~\ref{tab:published}). In the fourth configuration, $19$ customers at $\alpha=4$, root distance overtakes at $4.1$--$4.9\times$ the arcs. That crossing lies on a wide bracket, and no qualitative claim rests on it. ng-route memory with two remembered customers helps $f{+}h$ at $\alpha=4$, costs at $\alpha=2$, and trails the learned policy on every mean (Appendix~\ref{app:supp}). These are our draws and our ng-route implementation, so the claim concerns their distribution, not their solver.

\subsection{What the score moves, and whether the optimizer's settings matter}
\label{sec:exp-robust}

We first ask what the learned $h$ moves, re-running Algorithm~\ref{alg:alloc} at every layer on the learned policy's candidates under other scores (Table~\ref{tab:alloc}). Against root distance, the learned score reallocates $29\%$, $21\%$ and $13\%$ of the buckets at $m=15$, $20$ and $25$. The share of reallocated buckets falls with $m$ as the spare fraction falls, a second cause of the narrowing in Table~\ref{tab:transfer}. A control shuffles the same values across buckets within each layer. This destroys the table's information while changing the exact set at least as much as root distance does ($J_k=0.21$, $0.13$, $0.09$, against $0.26$, $0.17$, $0.13$ for root distance in Table~\ref{tab:alloc}). It gives a bound $3.6$--$5.1$ points \emph{worse} than root distance on $10/10$ instances for every seed, because random allocation starves buckets that need nodes (Appendix~\ref{app:alloc}). The gain lies in which buckets win. Second, Table~\ref{tab:sens} varies the optimizer's initialization, step size and step budget. Every setting beats ridge by at least $4.03$ points on at least $99$ of $100$ instances. Doubling the step budget changes the seed mean by $0.00$, and quadrupling it buys $0.27$ points at twice the seed spread. Ridge initialization buys up to two tenths of a point. The paper's runs reach $95\%$ of their final improvement by step $81$ (median, Appendix~\ref{app:sensitivity}).

\begin{table}[t]
\centering
\scriptsize

\begin{minipage}[t]{0.37\linewidth}
\centering
\caption{Width allocation of the learned policy against three rules.}
\label{tab:alloc}
\vspace{4pt}
\setlength{\tabcolsep}{2.5pt}
\renewcommand{\arraystretch}{1.08}%
\begin{tabular}{@{}lccc@{\hspace{6pt}}ccc@{}}
\toprule
& \multicolumn{3}{c}{$J_k$}
& \multicolumn{3}{c}{$B_k$} \\
\cmidrule(lr){2-4}
\cmidrule(l){5-7}
$m$ & RD & R0 & Ridge
    & RD & R0 & Ridge \\
\midrule
15 & 0.26 & 0.44 & 0.49 & 0.29 & 0.25 & 0.24 \\
20 & 0.17 & 0.32 & 0.38 & 0.21 & 0.20 & 0.19 \\
25 & 0.13 & 0.25 & 0.31 & 0.13 & 0.12 & 0.11 \\
\bottomrule
\end{tabular}%

\end{minipage}
\hfill
\begin{minipage}[t]{0.61\linewidth}
\centering
\caption{Sensitivity to the optimizer settings.}
\label{tab:sens}
\vspace{4pt}
\setlength{\tabcolsep}{2.4pt}
\renewcommand{\arraystretch}{1.08}
\begin{tabular}{@{}lrrrr@{\hspace{7pt}}lrrrr@{}}
\toprule
Setting & Gap & Spread & Gain & Wins
& Setting & Gap & Spread & Gain & Wins \\
\midrule
\textbf{Reference}$^{*}$
& 10.31 & 0.48 & 4.37 & 100
& \multicolumn{5}{l}{\textit{Step budget}} \\
\multicolumn{5}{@{}l}{\textit{Step size $\sigma_0$}}
& \quad 60 & 10.65 & 0.75 & 4.03 & 100 \\
\quad 0.025 & 10.48 & 1.06 & 4.19 & 100
& \quad 240 & 10.31 & 0.53 & 4.37 & 100 \\
\quad 0.05 & 10.40 & 0.46 & 4.27 & 100
& \quad 480 & 10.04 & 1.06 & 4.64 & 99 \\
\quad 0.2 & 10.30 & 1.01 & 4.38 & 99
& \multicolumn{5}{l}{\textit{Initialization}} \\
\quad 0.4 & 10.64 & 1.60 & 4.04 & 99
& \quad Zero & 10.48 & 0.64 & 4.20 & 100 \\
& & & & &
\quad Random & 10.37 & 0.77 & 4.31 & 100 \\
\bottomrule
\end{tabular}%

\end{minipage}

\vspace{2pt}
\begin{minipage}{\linewidth}
\raggedright
\scriptsize
\textit{Notes.}
\textbf{Table~\ref{tab:alloc}:} width 1024, ten instances per size, mean over layers and five seeds.
RD: root distance; R0: round~0.
$J_k$: overlap of the exact sets;
$B_k$: share of buckets reallocated.
\textbf{Table~\ref{tab:sens}:} uniform $m=15$, 100 test instances,
five seeds per setting. Each setting varies one
parameter of the reference$^{*}$ (ridge initialization,
$\sigma_0=0.1$, 120 steps).
Spread: best-to-worst seed spread.
Gain is paired relative to ridge (14.68\%).
Intervals in Appendix~\ref{app:sensitivity}.

\end{minipage}

\vspace{-3pt}
\end{table}

\section{Limitations and conclusion}
\label{sec:limitations}

Appendix~\ref{app:negative} reports what did not work. The $\Theta(m^5)$ precompute is charged, so the matched-arc advantage narrows with size, and we do not know where it reaches zero. The margin over ridge is smallest where the width cap binds hardest ($m=30$: $2.66$ points on $88$ of $100$), and the $m=40$ row that shows it recovering rests on $30$ instances. The precompute takes $26$~GB at $m=40$ and $78$~GB at $m=50$, where the packed state stops. The learned policy's gain is problem-dependent. It is zero on the asymmetric TSP, whose width-one relaxation is already tight, though the bias and the construction carry over (Appendix~\ref{app:tsp}). The uniform depot sits at a corner, as in the public benchmarks, so depot placement is not isolated from geometry. Slack is unmeasured above $20$ customers, so absolute gaps there are measured to our bound. Paired comparisons are unaffected.

\label{sec:conclusion}
The ranking that governs merging in a relaxed decision diagram is worth learning, and the way to learn it is not to imitate a stronger relaxation. A target defined as a minimum over a group of states is bounded by the group's most optimistic member and inherits the relaxation beneath it. The bias survives exactness and removing the model. Training the same policy on the bound it produces removes the target and its bias, and beats every imitation target we built, exact ones included.

\subsection*{AI use statement}

We used generative AI assistants (ChatGPT and Claude) in preparing this submission. Their
use was in three areas: drafting and revising manuscript text, including section
drafts that the authors then edited; writing the scripts that aggregate experiment outputs; and auditing the manuscript for internal consistency between its tables, figures and text.

Generative AI was not used to generate the research question, the relaxation, the merge
operator, the compiler or the experiment code, or the proof of Proposition~\ref{prop:validity},
and it produced no experimental results: every number reported here comes from runs of the
authors' own code.

All AI-assisted text and scripts were read, checked and re-run by the authors. We
take full responsibility for the content of this paper, including its claims, numbers and
artifacts.

\subsection*{Ethics statement}

This paper studies lower-bound certification for synthetic routing benchmarks. It involves no human subjects and no personal data, and we see no application-specific risks beyond those of optimization methods generally.

\subsection*{Reproducibility statement}

\begin{itemize}
    \item \textbf{Theoretical results.} Proposition~\ref{prop:validity}, that the compiled bound is valid for every ranking function $h$, is stated in Section~\ref{sec:ranking-validity} and proved in Appendix~\ref{app:proof}. Equation~\ref{eq:bias}, the bias on which Section~\ref{sec:bias} rests, is derived in Section~\ref{sec:bias-relaxation}. Appendix~\ref{app:monotone} states the non-monotonicity of bound quality in width and merge-key granularity that requires every comparison to be matched on cost rather than on width.
    \item \textbf{Algorithm and models.} The ranking score is Equation~\ref{eq:fplush} and the policy class Equation~\ref{eq:policy} (Sections~\ref{sec:ranking} and~\ref{sec:direct-objective}); the training objective is Equation~\ref{eq:objective}; the search, its step-size rule and its initialization are in Section~\ref{sec:direct-search}, with training and inference costs. Appendix~\ref{app:features} defines all $22$ table features and the $8$ per-state features of the \emph{State} class, including one feature that is constant in the implementation used for every reported run.
    \item \textbf{Experimental protocol.} Appendix~\ref{app:protocol} lists every experimental constant, imported by the scripts from one module. Development ($0$--$29$), training ($100+$) and test ($1000$--$1099$) seeds are disjoint, and disjointness is asserted before any experiment runs (Section~\ref{sec:exp-setup}). Instances are determined by family, size, seed and drone speed ratio (Appendix~\ref{app:generators}), so they are regenerated rather than distributed. The upper bound against which all gaps are computed, and the measurement of its slack, are in Appendix~\ref{app:ub}.
    \item \textbf{Registered analyses.} Every experiment whose reading could depend on its outcome had that reading registered beforehand; the criteria are in Appendix~\ref{app:prereg}. Appendix~\ref{app:negative} reports the analyses that did not come out as specified, including one registered criterion we judge unsound and therefore do not use, and the initialization and training-set-size studies.
    \item \textbf{Completeness and known defects.} Every reported configuration is complete on all its test instances, and a completeness check that detects missing and duplicate results is run before any table is built (Appendix~\ref{app:repro}). Appendix~\ref{app:defects} documents two defects found in the relaxation, the results withdrawn because of them, and the property tests that fail on the defective implementation and pass on the corrected one.
     \item \textbf{Source code and instructions.} The supplementary material contains the full source code in anonymized form: the compiler, the policy and training code, one shell script per experiment, the instance generators, the upper-bound ensemble, the completeness audit and the test suite. Appendix~\ref{app:repro} describes how experiments are run and checked; reproducing a table means running the numbered script for that experiment and then the completeness check.
\end{itemize}

\bibliography{iclr2027_conference}
\bibliographystyle{iclr2027_conference}
\appendix

\section{Two defects in the relaxation, and the tests that pin them}
\label{app:defects}

Our model allows the truck to revisit an already served customer solely to collect the drone. This complicates the relaxation because a merged node must retain the set of nodes that remain valid rendezvous points. We identified two implementation defects related to this mechanism. Both are now covered by regression and property tests that fail on the defective implementation and pass on the corrected one. The first inflated the apparent value of a memory rule. The second violated a property that the validity of the lower bound requires, and correcting it enlarged the relaxed diagrams, so every comparison at matched arcs was recomputed.

\subsection{Defect 1: phantom rendezvous}
\label{app:defect-phantom}

\paragraph{Invariant.}
For every state reachable in the exact diagram, the truck is located either at a served customer or at the depot:

$$
i_t \in \mathrm{served}\cup\{0\},
$$

and the same property holds for $i_c$. This follows by induction over the transition rules. A truck or combined arc to customer $j$ sets $i_t=j$ and adds $j$ to $\mathrm{served}$. A drone arc sets $i_t=r$ for a rendezvous node $r\in\{i_t,0\}\cup\mathrm{served}$, which is already served. No other transition changes the truck position.

\paragraph{Violation under merging.}
The merge operator intersects the $\mathrm{served}$ sets of its members and unions their rendezvous sets. A merged node can therefore retain a rendezvous point $r$ that belongs to the union but not to the intersection. A subsequent drone transition to $r$ then produces a state in which the truck is located at a customer absent from the merged $\mathrm{served}$ set.

This violation creates a zero-cost transition. Since the diagonal entries of the travel-time matrix satisfy $T[r,r]=0$, the truck can transition to its current position and mark that customer as served while advancing one layer. If this state is subsequently merged with others, the intersection can again remove $r$ from $\mathrm{served}$, allowing the same effect to propagate to descendants.

\paragraph{Effect on the apparent value of memory.}
Route-relaxation methods can restrict merging by requiring states to agree on selected customer information, as in ng-routes \citep{baldacci2011new} and decremental state space relaxation \citep{righini2008new}. Our implementation of the size-one geometric memory rule ranked candidates using $T[\text{node},1{:}]$ with a stable argsort. Because $T[c,c]=0$, the nearest customer to node $c$ is $c$ itself. The rule therefore retained only the bit corresponding to the truck's current node. This bit is constant for exact states and, unintentionally, prevents the invariant violation described above.

At $12$ customers and width $2048$, the defective implementation produced a gap of $8.9\%$ without memory and $3.1\%$ with the size-one geometric rule. After correcting the merge operator to preserve the invariant, both configurations produce a gap of $2.55\%$. The apparent improvement from memory in this experiment was therefore caused by the memory rule suppressing the defect rather than by a tighter route relaxation.

This result concerns only the size-one geometric rule evaluated on the defective implementation. The ng-route memory of size two reported in Section~\ref{sec:exp-published} uses a different rule and is evaluated on the corrected implementation. Its measured effect is therefore separate from this defect: it improves the bound at $\alpha=4$ and increases cost without improving the bound at $\alpha=2$.

Three oracle searches had also identified the size-one rule as unimprovable. Their search spaces could only remove or replace the retained bit and could not introduce additional structure. The result was therefore determined by the restricted move set and is not used as evidence in this paper.

\subsection{Defect 2: rendezvous containment}
\label{app:defect-containment}

\paragraph{Simulation property.}
Validity of the Lagrangian and linear programming bounds requires a simulation property between exact and relaxed states. For every exact state $x$ represented by a relaxed node $u$, each transition available from $x$ must also be available from $u$ at no greater cost. For our state representation, this requires

$$
\mathrm{served}(u)\subseteq\mathrm{served}(x)
$$

and

$$
\mathrm{rendez}(u)\supseteq\mathrm{served}(x),
$$

since every node served on the path to $x$ is a valid rendezvous point for $x$.

\paragraph{Violation.}
The defective implementation constructed successors using $\mathrm{served}$ alone and therefore discarded rendezvous options introduced by merging. We exhaustively checked the simulation property at $5$ customers for widths from $2$ to $128$. It failed for $9{,}772$ of $271{,}361$ checked $(\text{exact state},\text{relaxed node})$ pairs. A minimal counterexample occurs on a uniform development instance with seed $0$ and drone speed factor $\alpha=1$, used only in this test, with root-distance ranking at width $32$. The first violation occurs in layer~$3$.

\paragraph{Correction and computational effect.}
The corrected implementation propagates the rendezvous set through every transition. When two arcs produce identical raw targets in $(\mathrm{served},i_c,i_t,\tau)$, their rendezvous masks are unioned. This union preserves the state variables while retaining all available rendezvous options.

After the correction, we observe $0$ violations among $180{,}641$ checked pairs; the count differs from the pre-fix figure because the pairs are enumerated from the relaxed diagrams actually compiled, and the corrected merge operator produces different diagrams. Exact diagrams and restricted upper bounds remain unchanged. Lower bounds change by at most $0.4\%$. The corrected relaxed diagrams are, however, substantially larger: diagram size increases by $65\%$ at $12$ customers and by $88\%$ at $15$ customers. We therefore recomputed all comparisons at matched arcs that had been obtained with the defective implementation.

We did not observe an invalid bound before the correction. In particular, all $566$ checked optimal-path embeddings succeeded. These empirical checks are insufficient to certify validity, however, because the required simulation property was violated. The corrected implementation restores this property.

\subsection{Regression tests}
\label{app:defect-tests}

Both defects are covered by regression and property tests that fail on the pre-fix implementation and pass on the corrected implementation.

\begin{itemize}
\item \texttt{test\_truck\_node\_always\_served} compiles relaxed diagrams under several policies, widths, and instance families and checks the invariant of Appendix~\ref{app:defect-phantom} for every reachable node.

\item \texttt{test\_geometric\_memory\_is\_the\_self\_bit} reproduces the indexing behavior of the size-one geometric rule and preserves the explanation of the withdrawn results.

\item \texttt{test\_neighbourhood\_memory\_is\_a\_true\_neighbour} verifies that the corrected memory rule selects a customer other than the node itself.

\item \texttt{test\_simulation\_holds} exhaustively checks the containment property of Appendix~\ref{app:defect-containment} at small instance sizes across multiple widths and families.

\item \texttt{test\_known\_counterexample\_is\_fixed} fixes the instance, width, and layer of the original simulation violation as a regression case.
\end{itemize}

The complete test suite contains $1{,}217$ tests. It also cross-checks four independent sources on every benchmark instance: the published optimum, brute-force search, a subset dynamic program, and the decision diagram. These independent comparisons provide regression checks for both the optimization model and its implementation.

\subsection{Implications for the reported results}
\label{app:defect-implications}

Results obtained with the defective relaxation are not reported in this paper. All results that depend on relaxed compilation were recomputed using the corrected implementation. The supplementary code includes both merge operators for reproducibility, with the corrected implementation selected by default. The regression tests above fail on the defective implementation and pass on the corrected one. This makes it possible to reproduce the defect and its effect separately from the corrected results reported in the paper.

\section{The instance generators}
\label{app:generators}

Each instance is determined by its family, number of customers, random seed, and drone speed ratio $\alpha$. We include all four quantities in instance identifiers, cache keys, and result files. For example, \texttt{gen-uniform-m15-s1000-a2} denotes a uniform instance with $15$ customers, seed $1000$, and $\alpha=2$. Instances that differ only in $\alpha$ are treated as distinct problems because they have different travel times and bounds.

\paragraph{The two synthetic families.}
In \emph{uniform}, the $m$ customer locations are sampled independently and uniformly from $[0,100]^2$, while the depot is sampled from $[0,1]^2$. The depot is therefore concentrated near a corner of the customer region rather than distributed among the customers. This construction follows the convention of the public TSP-D benchmark instances of \citet{agatz2018optimization}. We reproduce the underlying spatial distribution rather than the published instances themselves: the benchmark files use integer-valued customer coordinates, whereas we sample customer locations continuously from the same region.

In \emph{single-centre}, both the customers and the depot are sampled from an isotropic Gaussian distribution centered at the origin with standard deviation $50$. The depot is therefore drawn from the same spatial distribution as the customers. Both synthetic families use a drone speed ratio of $\alpha=2$. A third \emph{double-centre} family is implemented in the released code but is not used in the experiments reported here.

The two families differ in both the spatial distribution of customers and the location of the depot relative to them. We therefore evaluate them as separate instance families and do not interpret differences between their results as effects of customer geometry alone.

\paragraph{The published distribution.}
The third family follows the generator of \citet{tang2024dual} as specified in their Section~8. For a given number of locations and drone speed ratio $\alpha$, locations are sampled uniformly from a $1000\times1000$ Euclidean plane. The first sampled location is designated as the depot and the remaining locations are customers. Truck travel distances are Euclidean, while drone travel distances are obtained by dividing the corresponding Euclidean distances by $\alpha$. Following their experimental protocol, we generate $10$ instances for each configuration with $\alpha\in\{2,4\}$.

The random seeds used by \citet{tang2024dual} are not published. We therefore generate new instances from the same distribution rather than reproducing their specific instances.

\paragraph{Instance-size convention.}
The size convention differs between our work and \citet{tang2024dual}. Their $m$ denotes the total number of locations, including the depot, whereas our $m$ denotes the number of customers. Their sizes $m\in\{15,20,25,30\}$ therefore correspond to our $m\in\{14,19,24,29\}$. Tables involving this distribution give both the number of customers and the number of locations.\footnote{Section~8 of \citet{tang2024dual} describes the generation loop using $n\in\{15,20,25,30,40,50\}$ while indexing configurations by $(m,\alpha)$, despite defining $m=n+1$. We interpret these values as numbers of locations because their results table reports the same values under ``Number of locations,'' and the surrounding text refers to the corresponding runs as $m\in\{15,20,25\}$. Our customer counts are therefore one smaller than the sizes reported in their tables.}

We report $14$ and $19$ customers ($15$ and $20$ locations). We do not compare against the published numbers of \citet{tang2024dual} (Section~\ref{sec:exp-setup}), and the ng-route results of Section~\ref{sec:exp-published} come from our own implementation.

\section{The per-state oracle in full}
\label{app:oracle}

\paragraph{Variants.}
We evaluate five variants at $m=10$ and width $1024$ on the same $100$ test instances, using a common upper bound.

\emph{table-coarse} is round~$0$: it uses $h_0$, the cost-to-go table obtained from the width-one diagram, the inexpensive estimate used throughout the paper.

\emph{table-wide} uses the same per-bucket $(k,i_c,i_t)$ lookup on a diagram of width $2W=2048$, the same source width as the imitation baseline of Section~\ref{sec:exp-baselines}. We do not charge the cost of constructing this diagram. This variant isolates the effect of obtaining a stronger cost-to-go table and serves as the reference for the corresponding per-state lookups.

\emph{state-exact} queries the same wide diagram using the full state representation $(\text{layer},\text{served set},i_c,i_t)$. An exact match is available for $18$--$21\%$ of states across instances. When no exact match is available, the lookup falls back to the coarse value.

\emph{state-subset} uses the exact match when available and otherwise selects the tightest node whose served set contains that of the query state. Together, exact and containing-node matches cover essentially all queries, with approximately $20\%$ handled by exact matches and $80\%$ by containing-node matches.

\emph{state-boot} applies the state-subset lookup after self-guided refinement of the guiding diagram. This variant tests whether refining the source of the per-state values can recover the performance of the coarse estimate.

\begin{table}[h]
\centering
\small
\caption{Per-state lookup at $m=10$ and width $1024$ over $100$ test instances. The cost of constructing the wide diagram is excluded. Differences are paired within instance, with negative values indicating worse performance than the corresponding reference.}
\label{tab:oracle}
\begin{tabular}{llrrlr}
\toprule
variant & addressed by & mean gap & vs.\ ref. & 95\% CI & wins \\
\midrule
table-wide & bucket & $2.42\%$ & --- & --- & --- \\
table-coarse (round~$0$) & bucket & $4.90\%$ & --- & --- & --- \\
state-subset & state & $11.60\%$ & $-9.18$ & $[-9.84,\ -8.53]$ & $0/100$ \\
state-exact & state & $11.66\%$ & $-9.24$ & $[-9.91,\ -8.58]$ & $0/100$ \\
state-boot & state & $11.76\%$ & $-6.86$ & $[-7.37,\ -6.38]$ & $0/100$ \\
\bottomrule
\end{tabular}

\vspace{0.4em}
\footnotesize
The reference is \emph{table-wide} for \emph{state-subset} and \emph{state-exact}, and \emph{table-coarse} for \emph{state-boot}. The latter comparison tests whether self-guided refinement can improve over the inexpensive estimate from which it starts.
\end{table}

\paragraph{Compiler control.}
The per-state variants use a separate compilation loop, which introduces a potential implementation confound. We therefore verify that \texttt{compile\_with\_state\_h} exactly reproduces the production compiler when supplied with a table-valued cost-to-go function. This test is executed before the oracle experiments. It ensures that the observed degradation is attributable to the per-state values rather than to differences between the two compilation implementations.

\section{How accurate does a cost-to-go have to be?}
\label{app:ablation}

Section~\ref{sec:ranking-validity} reports that a degraded cost-to-go estimate can be worse than using no estimate. We examine how this behavior depends on the accuracy of the estimate. Starting from $h_0$ at $m=15$ and width $1024$, we introduce controlled degradations while keeping the instances, upper bounds, and compiler settings fixed. We use root distance at the same width and on the same instances as the no-estimate baseline.

\begin{table}[h]
\centering
\small
\caption{Effect of degrading the cost-to-go estimate at $m=15$ and width $1024$ over $100$ instances. Differences are paired within instance against root distance at the same width. Positive values favor the variant.}
\label{tab:ablation}
\begin{tabular}{lrrlr}
\toprule
variant & mean gap & vs.\ no estimate & 95\% CI & wins \\
\midrule
round~$0$, $\lambda$ dropped from $f$ & $16.27\%$ & $+5.80$ & $[+5.41,\ +6.21]$ & $100/100$ \\
round~$0$ ($h_0$)        & $16.42\%$ & $+5.65$ & $[+5.00,\ +6.30]$ & $93/100$ \\
$10\%$ multiplicative noise       & $19.95\%$ & $+2.12$ & $[+1.38,\ +2.86]$ & $75/100$ \\
averaged over $i_c$               & $20.44\%$ & $+1.63$ & $[+1.11,\ +2.13]$ & $78/100$ \\
\emph{no estimate} (root distance) & $22.07\%$ & $0$ & --- & --- \\
$\lambda$ only, $h = 0$           & $22.74\%$ & $-0.67$ & $[-1.26,\ -0.11]$ & $41/100$ \\
$30\%$ multiplicative noise       & $24.24\%$ & $-2.17$ & $[-2.92,\ -1.43]$ & $30/100$ \\
\bottomrule
\end{tabular}
\end{table}

\paragraph{The improvement comes from the cost-to-go estimate.}
Retaining the Lagrangian multipliers while setting $h=0$ performs worse than root distance by $0.67$ points, with a $95\%$ confidence interval of $[-1.26,-0.11]$. This indicates that the improvement from $f{+}h$ is attributable to the cost-to-go estimate rather than to the use of Lagrangian multipliers in the ranking score.

\paragraph{Performance degrades with the quality of the estimate.}
Round~$0$ improves over root distance by $5.65$ points. Adding $10\%$ multiplicative noise reduces this improvement to $2.12$ points, while averaging over $i_c$ reduces it to $1.63$ points. Both variants remain better than the no-estimate baseline. With $30\%$ multiplicative noise, the effect reverses: the resulting gap is $2.17$ points worse than root distance, with worse performance on $70$ of the $100$ instances. These results show that sufficiently degraded cost-to-go estimates can be detrimental rather than merely uninformative. This behavior is relevant to imitation from biased targets, where errors can systematically alter the ordering used during compilation.

\paragraph{Reduced costs have no detectable effect on ranking in this experiment.}
Removing $\lambda$ from the root-distance term, while retaining the priced cost-to-go estimate, changes the gap by $+0.15$ points. The corresponding $95\%$ confidence interval is $[-0.42,+0.74]$, and the variant wins on $47$ of $100$ instances. We therefore do not observe a measurable effect from using reduced rather than raw accumulated costs in the ranking score on these instances. Reduced costs remain the principled representation when states within a layer have served different customers and their raw accumulated costs are not directly comparable. This ablation concerns only their role in state ranking. All variants retain the Lagrangian relaxation used to construct the bound and to obtain $h_0$.

\paragraph{Role of the accumulated-cost term.}
These experiments do not isolate the contribution of $f$ itself. The current compiler evaluates states using $f{+}h$ and does not support an $h$-only ranking rule. We therefore cannot determine from this ablation whether $h$ alone would provide comparable ranking performance.

\section{The upper bound: the ensemble and its slack}
\label{app:ub}

All gaps reported in this paper are computed relative to an upper bound that we construct. The quality of this upper bound therefore affects the magnitude of the reported absolute gaps. This appendix evaluates its slack where an independent reference is available.

The upper bound $\mathrm{UB}$ is the minimum over an ensemble of eight constructions. The ensemble contains two anytime primal heuristics, with width ladders ending at $2048$ and $8192$, and restricted $f{+}h$ diagrams at widths $2048$, $8192$ and $32{,}768$, each evaluated with the coarse cost-to-go and with a cost-to-go refined for two self-guided rounds at width $1024$. To assess slack, the comparison must use constructions outside this ensemble. We therefore use a restricted diagram of width $65{,}536$, which is wider than any diagram in the ensemble, and refine its cost-to-go for five self-guided rounds rather than two. If these more expensive constructions do not improve $\mathrm{UB}$, they provide no evidence of additional slack. An earlier version of this analysis compared $\mathrm{UB}$ with members of the ensemble itself. Since no member can improve on the minimum over that ensemble, we do not use that comparison here.

\paragraph{Exact measurement at $m=12$.}
At $m=12$, the optimum can be computed by a subset dynamic program, allowing the slack to be measured exactly. Across $30$ uniform instances, $\mathrm{UB}$ equals the optimum on every instance. The mean slack is $0.00\%$ and the maximum slack is $0.00\%$. The wider construction also fails to improve $\mathrm{UB}$ on any instance. The weakest ensemble member, the anytime heuristic at width $2048$, is nevertheless above the optimum on individual instances, by $0.95\%$ on one of them, so the minimum over the ensemble is doing work. At this size, the reported gaps are therefore gaps to the exact optimum.

\paragraph{Lower bounds on slack at $m=15$ and $m=20$.}
At $m=15$ and $m=20$, the optimum is unavailable. We can therefore measure only the improvement obtained by constructions outside the ensemble, which provides a lower bound on the slack of $\mathrm{UB}$. Across $30$ uniform instances, this improvement is $0.00$ points on average at $m=15$, with a maximum of $0.00$ points. At $m=20$, the mean improvement is $0.12$ points and the maximum is $1.18$ points. Thus, the wider and more refined construction does not improve $\mathrm{UB}$ at $m=15$. At $m=20$, it improves $\mathrm{UB}$ on a subset of instances, with an improvement of up to $1.18$ points.

\begin{table}[h]
\centering
\small
\caption{Slack in the upper bound over $30$ uniform instances per size. At $m=12$, the optimum is available and slack is measured exactly. At $m=15$ and $m=20$, the reported values are lower bounds on slack obtained from constructions outside the upper-bound ensemble.}
\label{tab:ubslack}
\begin{tabular}{lccc}
\toprule
& $m=12$ & $m=15$ & $m=20$ \\
\midrule
mean slack (points) & $0.00$ & $0.00$ & $0.12$ \\
maximum (points) & $0.00$ & $0.00$ & $1.18$ \\
measured against & optimum & wider search & wider search \\
\bottomrule
\end{tabular}
\end{table}

\paragraph{Scope of the slack analysis.}
The registered threshold for reporting absolute gaps was one percentage point. The mean slack measurements for all three evaluated sizes fall below this threshold. Absolute gaps at $m\leq20$ are therefore reported under this criterion. Above $20$ customers they are gaps to our upper bound (Section~\ref{sec:limitations}).

This analysis has two limitations. First, it extends only to $m=20$. At $m\geq25$, including the $m=40$ row of Table~\ref{tab:transfer}, the ensemble is the strongest upper-bound construction available in our experiments. We therefore do not report a slack estimate at these sizes, since comparison with the ensemble itself would not provide an independent measurement.

Second, the main paired comparisons do not rely on the upper bound being exact. Methods evaluated on the same instance use the same $\mathrm{UB}$. For two lower bounds $\mathrm{LB}_1$ and $\mathrm{LB}_2$, the difference between their reported gaps is
\[
\frac{\mathrm{LB}_2-\mathrm{LB}_1}{\mathrm{UB}}.
\]
The common upper bound therefore preserves the ordering of the two lower bounds, although its slack can rescale the magnitude of the reported difference. This applies to every paired comparison in Sections~\ref{sec:exp-fh}--\ref{sec:exp-robust} and to the ablations in Appendix~\ref{app:ablation}. The slack analysis is therefore required for interpreting absolute gaps, but not for determining which method produces the tighter lower bound at matched arcs.

\section{The feature set}
\label{app:features}

The policy in Equation~\ref{eq:policy} maps a feature vector
$\phi(k,i_c,i_t)\in\mathbb{R}^{22}$ to a correction of the coarse cost-to-go
$h_0$. Features are computed once per instance and evaluated once for each table
entry, one per bucket, allowing the complete table to be obtained with a single matrix product.
All time-valued quantities are normalized by $L$, the median of the positive
entries of the truck travel-time matrix $T$ for the corresponding instance. This
normalization allows the same policy to be applied across instance sizes.

Let $n$ denote the number of nodes including the depot, and let $m$ denote the
number of customers. We write $\lambda\in\mathbb{R}^{m}$ for the Lagrangian
multipliers obtained from the width-one diagram and
$\lambda^{+}\in\mathbb{R}^{n}$ for the same vector padded with zero at the depot
index.

\begin{table}[h]
\centering
\small
\caption{The $22$ features of the policy, computed once per table entry
$(k, i_c, i_t)$. Every quantity with units of time is divided by $L$, the median
of the positive entries of the truck travel time matrix, which is what allows a
policy trained at one problem size to be applied at another.}
\label{tab:features}
\begin{tabular}{rlp{7.6cm}}
\toprule
\# & definition & role \\
\midrule
1 & $k / m$ & depth through the diagram \\
2 & $(m - k) / m$ & customers still to serve \\
3 & $T[i_c, i_t] / L$ & distance between the two position components \\
4 & $T[i_t, i_c] / L$ & reverse distance, which differs when $T$ is asymmetric \\
5 & $T[0, i_c] / L$ & depot distance of the combined node \\
6 & $T[0, i_t] / L$ & depot distance of the truck node \\
7 & $\min_{j \neq i_c} T[i_c, j] / L$ & minimum outgoing distance from $i_c$ \\
8 & $\min_{j \neq i_t} T[i_t, j] / L$ & minimum outgoing distance from $i_t$ \\
9 & $\overline{T[i_c, \cdot]} / L$ & mean outgoing distance from $i_c$ \\
10 & $\overline{T[i_t, \cdot]} / L$ & mean outgoing distance from $i_t$ \\
11 & $\max_j T[i_c, j] / L$ & maximum outgoing distance from $i_c$ \\
12 & $\max_j T[i_t, j] / L$ & maximum outgoing distance from $i_t$ \\
13 & $\lambda^{+}[i_c] / L$ & Lagrangian multiplier at $i_c$ \\
14 & $\lambda^{+}[i_t] / L$ & Lagrangian multiplier at $i_t$ \\
15 & $\overline{\lambda^{+}} / L$ & mean Lagrangian multiplier \\
16 & $\max \lambda^{+} / L$ & maximum Lagrangian multiplier \\
17 & $h_0(k, i_c, i_t) / L$ & coarse cost-to-go being corrected \\
18 & $\mathbf{1}[i_c = i_t]$ & indicator that the drone is with the truck \\
19 & $\mathbf{1}[i_c = 0]$ & indicator that the vehicles were last together at the depot \\
20 & $\mathbf{1}[i_t = 0]$ & indicator that the truck is at the depot \\
21 & $m / 25$ & normalized problem size \\
22 & constant $0.5$ & constant feature; see below \\
\bottomrule
\end{tabular}
\end{table}

\paragraph{Feature 22 is constant.}
Feature~22 was intended to encode the drone speed ratio. Due to the way this
field is read in the implementation, its default value is always used, making
the feature equal to $0.5$ for every instance and table entry. We retain the
feature in the description because all reported experiments were run with this
implementation, and removing it would require rerunning them. Since the feature
is constant across instances and entries, it carries no information about the
drone speed ratio. In particular, the policy has no direct access to this
parameter in the reported transfer experiments.

\paragraph{Features excluded from the table policy.}
The served set is not included in the table-level feature representation. A
per-state cost-to-go that depends on the served set can be obtained from a wider
relaxed diagram, but Section~\ref{sec:bias-oracle} shows that using such values degrades
the resulting bound. The elapsed desynchronization time $\tau$ is also absent
because the table is indexed only by $(k,i_c,i_t)$.

We separately evaluate the \emph{State} class of Section~\ref{sec:ablation-class}, with one optimizer seed and eight additional features
computed from each raw state's served set and $\tau$, listed in
Table~\ref{tab:state-features}. On uniform instances at $m=15$, this policy
improves by $0.34$ points over the $22$-feature policy. This is below
the registered threshold of $2.0$ points for concluding that per-state
information provides a meaningful improvement. Section~\ref{sec:ablation-class}
reports the full comparison. The per-state oracle in
Section~\ref{sec:bias-oracle} provides a complementary test of the same
question.

\begin{table}[h]
\centering
\small
\caption{Eight per-state features added by the \emph{State} class of Section~\ref{sec:ablation-class}; every other learned result uses only the $22$ features of Table~\ref{tab:features}. These features
are computed for each raw state rather than for each table entry. Here $U$ is the
set of customers not yet served by the state.}
\label{tab:state-features}
\begin{tabular}{rl}
\toprule
\# & definition \\
\midrule
23 & $|U| / m$ \\
24 & $\sum_{j \in U} T[i_t, j] / L$ \\
25 & $\min_{j \in U} T[i_t, j] / L$ \\
26 & $\max_{j \in U} T[i_t, j] / L$ \\
27 & $\min_{j \in U} T[i_c, j] / L$ \\
28 & $\sum_{j \in U} \lambda^{+}[j] / L$ \\
29 & $\tau / L$ \\
30 & $|\mathrm{served}| / \max(k, 1)$ \\
\bottomrule
\end{tabular}
\end{table}

\paragraph{Computational cost.}
The instance-level quantities require $O(n^2)$ computation and are evaluated
once per instance. The complete table is then produced by a single matrix
product of size $O(m^3)\times22$. On the largest instances considered,
inference takes approximately $0.1$ seconds, compared with $21$--$39$ seconds
for diagram compilation. We nevertheless include inference in every comparison at matched arcs by converting its runtime to arc equivalents using the
compiler throughput measured on the same instance.

\section{Protocol constants and how they are fixed}
\label{app:protocol}

All experimental constants are defined in a single protocol module and imported by the scripts that use them. Experiment-specific modules do not maintain separate copies. The test suite checks agreement with the protocol before experiments are run, preventing inconsistent hard-coded values across scripts. This centralization ensures that experiments intended to share a configuration use the same settings.

\begin{table}[h]
\centering
\small
\caption{Protocol constants used throughout the experiments.}
\label{tab:protocol}
\begin{tabular}{llp{0.46\textwidth}}
\toprule
constant & value & what it fixes \\
\midrule
\multicolumn{3}{l}{\emph{Instances}} \\
development seeds & $0$--$29$ & design and development; excluded from reported results \\
training seeds & $100+$ & imitation fits and policy search \\
test seeds & $1000$--$1099$ & final reported results \\
$N_{\text{test}}$ & $100$ & instances per configuration \\
$N_{40}$ & $30$ & instances in the $m=40$ configuration (Table~\ref{tab:transfer}) \\
$N_{\text{pub}}$ & $10$ & instances per published configuration \\
$N_{\text{slack}}$ & $30$ & instances for the upper-bound slack check \\
\midrule
\multicolumn{3}{l}{\emph{Compilation}} \\
$W$ & $1024$ & operating width for $12$--$30$ customers \\
$W_{40}$ & $2048$ & operating width at $m=40$, above the bucket floor $1681$ \\
RD ladder & $512$--$8192$ & root-distance widths for matched-arc comparisons \\
max arcs & $6\times10^{7}$ & compiler arc ceiling for $m\leq30$, re-exported from the compiler; raised through \texttt{DD\_MAX\_ARCS} for the $m=40$ row, whose single compilations reach $239$M arcs \\
Lagrangian iterations & $200$ & subgradient steps per bound \\
ng memory & $2$ & customers retained in the ng-route configuration \\
\midrule
\multicolumn{3}{l}{\emph{Training}} \\
training set & $8$ instances & equal at $m=15$ and $m=25$ \\
optimizer seeds & $0$--$4$ & five seeds per headline policy \\
steps & $120$ & evolution-strategy steps \\
$\sigma_0$ & $0.1$ & initial step size \\
initialization & ridge, zero, random & ridge is the method; the others in Section~\ref{sec:exp-robust} and Appendix~\ref{app:sensitivity} \\
sample-efficiency & $4$, $8$, $16$, $24$, $32$ & training-set sizes, one seed, Appendix~\ref{app:negative} \\
\midrule
\multicolumn{3}{l}{\emph{Controls}} \\
exact-target size & $8$ customers & size at which the exact cost-to-go is computed \\
bootstrap & $10{,}000$ resamples & paired within instance \\
\bottomrule
\end{tabular}
\end{table}

The protocol module also defines constants for one analysis that was not completed and is not reported: the attainable-improvement reference search of Appendix~\ref{app:prereg} ($200$ compilations per instance). The $\sigma$ sweep over $\{0.025,0.05,0.2,0.4\}$ and the $32$-instance point of the sample-efficiency curve, missing from the submitted version, are reported in Appendices~\ref{app:sensitivity} and~\ref{app:negative}. Two entries in Table~\ref{tab:protocol} are determined by the implementation rather than treated as independent experimental choices. The operating width follows the bucket-floor constraint described in Section~\ref{sec:exp-setup}. The arc ceiling is read by the compiler from the environment at import time and is re-exported by the protocol module rather than duplicated.

The protocol also distinguishes between the self-guided rounds used in the upper-bound ensemble and those used in the frontier experiment. These quantities serve different experimental roles and are defined separately in the implementation, even when their numerical values coincide. Keeping them separate prevents changes to one experiment from implicitly changing the upper bounds used throughout the paper.

\section{Reproducing the results}
\label{app:repro}

The supplementary code provides one shell script for each experiment. Each script invokes a single Python driver and validates the resulting output. Scripts are numbered according to their dependencies and can also be executed independently. For example,
\begin{center}
\small
\texttt{./sh/run\_03\_ranking.sh}
\end{center}

Experiment logic is separated from job scheduling. Each driver can either execute its commands directly or emit them as independent jobs for external scheduling. The execution environment does not change the experimental configuration. In particular, every command the drivers emit sets the first test seed explicitly, because the evaluation modules otherwise default to development seeds. The same instances are therefore evaluated whether the commands are run manually, submitted through a job array, or executed through the complete pipeline.

\paragraph{Completeness checks.}
We verify experimental completeness at the level of individual $(\text{instance},\text{configuration})$ pairs rather than by file size or row count. For each experiment, the repository defines the expected evaluation grid and checks the output for both missing and duplicate entries using
\begin{center}
\small
\texttt{python scripts/check\_complete.py}
\end{center}
An experiment is considered complete only when every expected $(\text{instance},\text{configuration})$ pair occurs exactly once.

This check is necessary because some evaluation modules append results to existing files. Re-running such a module can create duplicate rows, while an interrupted evaluation can omit complete configurations without producing an obviously incomplete file. The audit detects both cases. Each experiment script also specifies whether it can be safely re-run or requires its previous output to be removed.

\paragraph{Computational cost.}
All experiments in the submitted version were run on a single workstation with $24$ CPU cores and $32$~GB of memory. The $m=30$ configuration of Table~\ref{tab:transfer} for four of the five $m{=}15$-trained seeds, the fifth $m{=}25$-trained seed, the sensitivity study of Appendix~\ref{app:sensitivity}, the $m=40$ row and the asymmetric TSP experiment of Appendix~\ref{app:tsp} were run on one shared node with $112$ cores and $300$~GB. The complete experimental pipeline requires approximately $250$ CPU-hours, with most of the computation spent on the transfer grid and policy search. Independent runs were parallelized across the available cores when memory permitted.

Memory, rather than the number of CPU cores, is the main constraint at larger instance sizes. One process at $30$ customers peaks at about $3.5$~GB, including the upper-bound construction and the cost-to-go precompute. The precompute grows as $\Theta(m^5)$ and reaches $26$~GB at $40$ customers, so at that size memory, not the number of cores, limits how many instances run concurrently.

\section{The two training pipelines}
\label{app:pipeline}

\begin{figure}[t]
  \centering
  \includegraphics[width=\linewidth]{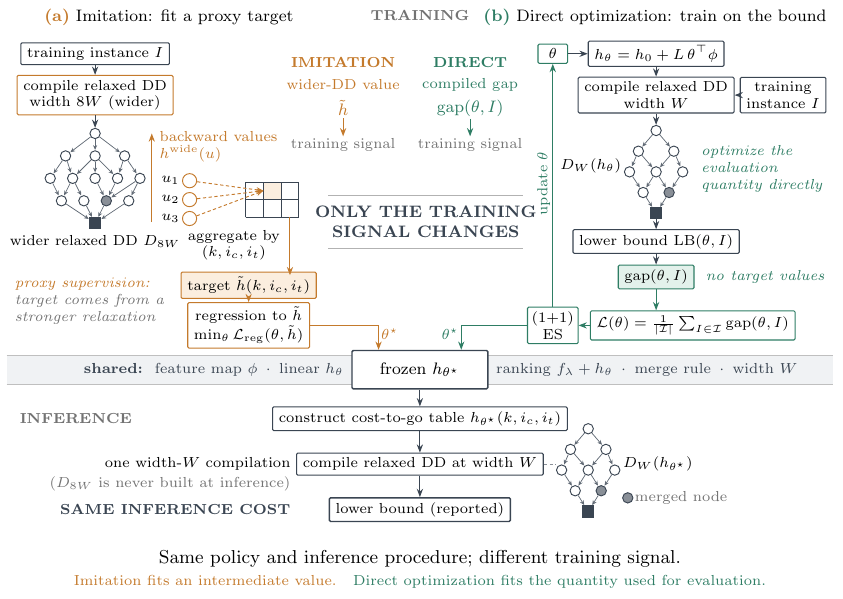}
  \caption{\textbf{Imitation fits an intermediate cost-to-go; the learned policy is trained on the compiled bound.}
Both methods train the \emph{same} policy $h_\theta = h_0 + L\,\theta^{\top}\phi$, a cost-to-go table indexed by $(k, i_c, i_t)$, and deploy it identically; only the training signal differs.
\textbf{(a)~Imitation.} For each training instance $I$, a wider relaxed DD is compiled ($D_{8W}$ in the drawing; the imitation baseline of Section~\ref{sec:exp-baselines} uses $2W$) and a backward pass yields values $h^{\mathrm{wide}}(u)$ for its nodes. These values are aggregated over all states sharing a bucket $(k, i_c, i_t)$ to form the target $\tilde h$, and $\theta$ is fit by regression to $\tilde h$. The supervision is therefore an intermediate quantity produced by a different, stronger relaxation, not the bound that is ultimately evaluated.
\textbf{(b)~Training on the bound.} The current $h_\theta$ is used by the operating compiler at width $W$ to build $D_W(h_\theta)$, whose lower bound $\mathrm{LB}(\theta, I)$ defines $\mathrm{gap}(\theta, I)$. A (1+1)-ES minimizes $\mathcal{L}(\theta) = \frac{1}{|\mathcal{I}|}\sum_{I \in \mathcal{I}} \mathrm{gap}(\theta, I)$ using only the bound each compilation returns: no target values are constructed and no gradients are propagated through the compiler.
\textbf{Shared components.} The feature map $\phi$, the linear policy class, the ranking rule $f_\lambda + h_\theta$, the merge rule, and the operating width $W$ are identical in both arms.
\textbf{Inference.} Either frozen $h_{\theta^\star}$ is converted into a cost-to-go table and used in a single width-$W$ compilation, so deployment cost is the same for both methods; the wider diagram is used only during imitation training.
Solid arrows denote computation, dashed arrows denote aggregation or correspondence, and the loop arrow denotes the ES update. Gray nodes are merged nodes; black squares are terminals.}
\label{fig:training-signal}
\end{figure}

Figure~\ref{fig:training-signal} draws the imitation pipeline of Section~\ref{sec:bias} and the pipeline that trains on the bound (Section~\ref{sec:direct}) side by side. Both end at the same inference procedure.

\section{Extended related work}
\label{app:related}

\paragraph{Learning inside decision diagrams.}
\citet{cappart2019improving} introduced machine learning for directly improving DD relaxation bounds by using deep reinforcement learning to select variable orderings for relaxed and restricted DDs. This approach was later extended to branch and bound \citep{cappart2022improving}. \citet{patel2026heuristic} learn node-selection heuristics for restricted DDs using supervision from exact Pareto frontiers. Other approaches to tightening DD bounds include peel-and-bound \citep{rudich2022peel}. These methods do not learn a cost-to-go function for ranking states during merging under a fixed width. Existing learned approaches instead act on discrete ordering or selection decisions, often using imitation or reinforcement learning and, in some cases, exact solutions. We instead rank states using $f{+}h$ in Lagrangian reduced costs and train $h$ directly against the bound produced by compilation.

\paragraph{Learned cost-to-go for search.}
Learning cost-to-go estimates to guide search is well established. In A$^{*}$, admissibility is required to preserve optimality, and recent work formulates heuristic learning as a constrained optimization problem to maintain this property \citep{futuhi2026learning}. Domain-independent dynamic programming and beam search also use learned state evaluations to guide exploration \citep{kuroiwa2023domain}. Related learning-to-search methods include graph-network policies for branching \citep{gasse2019exact}. In these settings, the learned estimate changes the search trajectory and can affect the returned solution or the effort required to prove optimality, so accuracy and admissibility are central requirements. Our setting differs because $h$ is used only to rank states before merging. It changes which states remain separate and therefore affects the tightness of the relaxed bound, but not its validity. Any ranking function can be used without invalidating the relaxation. The accuracy requirements are nevertheless consequential for bound quality: Appendix~\ref{app:ablation} shows that $10\%$ multiplicative noise on $h$ removes $3.5$ of the $5.65$ percentage-point improvement obtained from the cost-to-go estimate, while $30\%$ noise performs worse than using no cost-to-go estimate.

\paragraph{Optimizing a bound rather than imitating labels.}
Several recent approaches train models directly against an optimization bound rather than supervised labels. \citet{demelas2024predicting} predict Lagrangian multipliers for mixed-integer linear programs by optimizing the resulting dual bound without supervision. \citet{parjadis2023learning} similarly learn multipliers for the TSP by directly maximizing the bound. Related unsupervised approaches to pricing and state dominance have been studied for shortest-path and combinatorial pricing problems \citep{chen2026neural,basso2026learning}. When gradients through the solver are unavailable, alternative approaches construct differentiable surrogates: perturbed optimizers \citep{berthet2020learning}, black-box differentiation through combinatorial solvers \citep{pogancic2020differentiation}, and the broader decision-focused and predict-then-optimize frameworks \citep{elmachtoub2022smart,mandi2024decision}. These methods typically optimize objectives associated with LP or Lagrangian duals for which subgradients or differentiable surrogates can be constructed. Relaxed DD compilation is instead a non-differentiable combinatorial procedure. We therefore optimize the ranking policy through compilation using a derivative-free $(1+1)$ evolution strategy, with one compilation per objective evaluation. We also study why the natural imitation alternative fails in this setting: backward values extracted from a wider relaxed diagram are systematically optimistic, by an amount governed by the relaxation beneath each node (Appendix~\ref{app:biasmeasure}), so training on them can assign favorable rankings to states whose low target values arise from relaxation rather than from better futures.

\paragraph{Refining the state space instead of the ranking.}
An alternative way to strengthen a relaxation is to refine the state space itself. Dynamic discretization discovery iteratively introduces time points into time-expanded networks \citep{boland2017continuous,van2023dynamic}. Route-relaxation methods such as ng-routes \citep{baldacci2011new} and decremental state-space relaxation \citep{righini2008new} retain additional partial-path information to eliminate short cycles. These approaches operate on a different component of the relaxation: they determine which distinctions are retained in the state representation, whereas we hold the state representation fixed and learn the ranking used when merging becomes necessary. The two mechanisms can be combined; Section~\ref{sec:exp-published} evaluates ng-route memory in addition to our ranking rule. Section~\ref{sec:bias-oracle} tests the distinction more directly: even with free access to per-state values from a wider diagram, finer cost-to-go addressing produces a weaker bound on every instance evaluated.

\paragraph{Why this matters for a problem that is hard to solve exactly.}
Exact TSP-D methods reach roughly $39$ customers \citep{roberti2021exact}, while the branch-and-bound method of \citet{poikonen2019branch} is evaluated on smaller benchmark instances. Methods trained by imitating optimal solutions are consequently limited to instance sizes for which such solutions can be obtained. Our approach requires no solved training instances because the training objective is the bound produced by compilation. A policy can therefore be trained at one instance size and applied unchanged at another: Section~\ref{sec:exp-direct} reports a policy trained at $m=15$ reaching $13.76\%$ at $m=20$ against $22.08\%$ for round~$0$, and Section~\ref{sec:exp-published} reports frozen policies trained at $m=25$, five optimizer seeds, on an independently defined distribution.

\section{Proof of Proposition~\ref{prop:validity}}
\label{app:proof}

The score affects only which candidate states are kept as exact nodes and which are assigned to their bucket's merge block (Algorithm~\ref{alg:alloc}). Changing $h$ therefore changes this partition but does not alter the arc costs or the merge operator. For any such partition, each merged node takes the most permissive value of every state component over its members. Every transition available from a member state is therefore represented by the merged node at no greater cost. Consequently, every feasible solution of the original problem has a corresponding root-to-terminal path in $\mathcal{D}_h$ whose cost is no greater. The shortest root-to-terminal path in $\mathcal{D}_h$ is therefore a lower bound on the optimum. This is the standard validity argument for relaxed decision diagrams \citep{bergman2016discrete} and does not depend on how the partition is selected. \qed

\section{Refinement is not monotone}
\label{app:monotone}

Increasing the granularity of the merge key or the compilation budget does not necessarily produce a tighter bound. The partitions induced at different widths or granularities need not be nested. A finer merge key can therefore produce a different partition rather than simply subdividing the blocks obtained with a coarser key, and the resulting shortest path can be weaker.

Our relaxation partitions each layer into at least $(m+1)^2$ buckets before applying the width cap, with one bucket for each pair of positions. Remembering $q$ customers in the merge key multiplies this minimum number of buckets by $2^{q}$. As this floor approaches $W$, an increasing fraction of the width budget is required simply to represent the partition, leaving fewer nodes available to retain promising states separately. Section~\ref{sec:exp-setup} derives the operating width from this constraint.

\paragraph{The operating width.}
The floor is a lower bound on $W$, not a choice of it. For the main experiments we fix one width across instance sizes so that the compilation budget is comparable, and set it from the largest size in the main study: for $m=30$, $(m+1)^2=961$, hence $W=1024$, the next power of two, for every instance with $12$--$30$ customers. At $m=12$ this is roughly six times the minimum admissible width of $169$, so merging is less frequent and the ranking policy has less influence; we use $m=12$ chiefly for the upper-bound and imitation experiments rather than the main comparisons. For larger instances we increase $W$ only when $1024$ no longer satisfies the floor: the thresholds are $(40+1)^2=1681$ and $(50+1)^2=2601$, giving widths of $2048$ and $4096$.

This behavior follows from imposing a fixed per-layer width, as in restricted diagrams and beam search. \citet{tang2024dual} use a different budget, limiting the number of nodes retained within each bucket to $M$. Their Remark~4 gives a diagram size of $O(Mn^{3})$, without the same minimum-width constraint. The two budgets are comparable near $M=W/(m+1)^2$ but diverge as $m$ increases. We retain the fixed-width formulation because the learned ranking operates directly on this budget: the width cap determines how capacity is allocated across the layer and therefore makes state ranking consequential. As a result, bound quality should not be assumed to vary monotonically with compilation budget, and comparisons between ranking or merging rules must control for computational cost rather than relying on equal widths. Section~\ref{sec:experiments} compares methods at matched arcs throughout.

\section{Registered analyses}
\label{app:prereg}

Several experiments admit multiple plausible interpretations depending on their outcomes. To avoid choosing these interpretations retrospectively, we specified the criteria below before running the corresponding experiments. The criteria were implemented in the experimental scripts before evaluation, and the repository history records their implementation.

\paragraph{Transfer criterion.}
We consider a frozen policy to transfer to a configuration if it improves the gap over ridge by at least $2.0$ points and the paired bootstrap confidence interval excludes zero. Results that do not satisfy both conditions are classified as failures to transfer, irrespective of the sign of the mean difference. Section~\ref{sec:exp-direct} reports all configurations.

\paragraph{Policy class.}
We compare three policy classes under the same objective, training instances, and optimizer: the linear model over table features used throughout the paper; the \emph{State} class, the same model extended with eight features computed for individual states; and a two-layer perceptron over the table features, which has approximately seventeen times as many parameters and receives twice the step budget to reduce the effect of under-training. If the linear model is within $1.0$ percentage point of the perceptron, we treat capacity as unlikely to be the limiting factor and retain the linear model. If the perceptron improves over the linear model by at least $2.0$ points, we repeat the seed-sensitivity analysis using the perceptron, in which case the comparison with imitation is no longer fully controlled for policy class. If the per-state model improves over the linear model by at least $2.0$ points, this provides evidence that per-state information can be useful under training on the bound even when it is ineffective under imitation. The perceptron comparison has an additional limitation: the optimizer is derivative-free, and optimizing several hundred parameters with only a few hundred evaluations may be difficult, so a weak perceptron result reflects the combination of policy class and optimization procedure. This limitation does not apply to the lower-dimensional linear and per-state models.

\paragraph{Exact-target control.}
At $m=8$ the exact cost-to-go can be computed, allowing training targets to be compared while holding features and policy class fixed. We evaluate this control at the training size and at $m=15$, with three outcomes specified in advance. If the learned policy improves over the best available imitation target, including exact and mean-aggregated targets, by at least $1.0$ percentage point with a confidence interval excluding zero, we interpret the result as evidence that training on the bound outperforms imitation in this setting. If the difference is smaller than $1.0$ point or its interval includes zero, we restrict the conclusion to the bias of relaxation-derived or min-aggregated targets. If Exact/Mean imitation improves over the learned policy by at least $1.0$ point, we treat the target-bias mechanism rather than training on the bound as the primary contribution of the experiment.

\paragraph{Share of attainable improvement.}
To quantify the fraction of available improvement a method recovers, we define the attainable span as $\mathrm{gap}(h_0)-\mathrm{gap}(\text{reference search})$ and, for a method $M$, the share $\big(\mathrm{gap}(h_0)-\mathrm{gap}(M)\big)/\big(\mathrm{gap}(h_0)-\mathrm{gap}(\text{reference search})\big)$, computed as a ratio of means so that all methods use the same denominator. The reference search performs $200$ compilations independently for each instance. We call it a reference search rather than the optimum of the policy class because it may optimize directly on the instance it is evaluated on, and we report its incumbent curve to assess whether it has stabilized: if the incumbent continues to improve at $200$ compilations, the span is underestimated and the shares overestimated. Because the reference search requires $200$ additional compilations per instance, this analysis uses $10$ instances rather than $100$, with numerator and denominator computed from the same $10$. The reference search was not completed for this version and no share is reported; we keep the specification so that the eventual result cannot be read selectively.

\paragraph{Self-guided baseline.}
Self-guided $f{+}h$, in which the cost-to-go from one compilation guides the next, provides a non-learning baseline. We compare it with the learned policy at matched arcs, including all auxiliary compilations. If self-guided $f{+}h$ achieves comparable bound quality at comparable cost, we do not attribute the improvement to learning. The specific ratio criterion originally attached to this baseline, and why it was found unsound, is described in Appendix~\ref{app:negative}.

\section{What did not work}
\label{app:negative}

We evaluated several alternatives that did not improve the final method, including two analyses whose interpretation was specified in advance. We report them because they distinguish failures of the training signal from failures of model capacity, target construction, and experimental design.

\paragraph{Imitating a cost-to-go.}
Training the ranking policy on backward values from a wider diagram improves over the hand-designed cost-to-go: with $140$ training instances, ridge gains $2.53$ points over round~$0$. Training the same policy class on the bound performs substantially better, improving by a further $4.37$ points on all $100$ test instances at uniform $m=15$ (Section~\ref{sec:exp-direct}). The difference is not specific to relaxed targets. At the size where exact backward values are computable, imitation of exact targets remains $1.88$ points worse than the learned policy, and evaluated at $m=15$ the difference is $3.27$ points (Section~\ref{sec:ablation-class}).

\paragraph{Improving the imitation target.}
Replacing the $2W$ source refined for two self-guided rounds by an $8W$ source refined for eight increases the fitted model's gap from $15.20\%$ to $16.75\%$ at $m=15$. With mean aggregation, the same change increases it from $15.44\%$ to $19.12\%$. Exact values aggregated by minimum yield $16.46\%$, against $16.42\%$ for round~$0$. Improving the fidelity of the target to the source diagram does not produce a better ranking policy, because the ranking objective depends on which states remain separate after merging rather than on pointwise accuracy. The exception is evaluating the values under the multipliers used at inference, the correction Section~\ref{sec:bias-multipliers} predicts and the only variant that improves with the stronger source.

\paragraph{Increasing policy capacity.}
Removing the learned representation entirely and querying per-state values from a wider diagram degrades the bound on all $100$ instances, by $9.24$ points for exact-match lookup and $9.18$ for the containing-node rule relative to the wide diagram's own table (Section~\ref{sec:bias-oracle}). Increasing capacity does little in the other direction: a perceptron and a per-state policy both perform within $0.35$ points of the linear policy (Section~\ref{sec:ablation-class}), and gradient-boosted trees improve over ridge by $0.26$ and $0.18$ points on average (with eight and $140$ training instances) but are $0.56$ points worse at uniform $m=20$ with eight instances ($[-0.77,-0.33]$, better on $28/100$).

\paragraph{A registered criterion with an invalid reference.}
Before training any policy we specified a criterion for whether learning was necessary: a self-guided procedure recovering at least $70\%$ of the gain available from a reference cost-to-go while using no more than twice the arc count. Let $C$ be the improvement of the reference over round~$0$ and $B$ the largest improvement of a self-guided round whose cumulative arcs do not exceed twice those of round~$0$; the reference for $C$ was a width-$2048$ diagram whose construction was not charged. The procedure recovered $B/C$ of $96\%$ on uniform $m=15$, $94\%$ on uniform $m=20$, and $98\%$ on single-centre $m=15$, improving over round~$0$ in each configuration. The ratio is nevertheless not a valid measure of attainable improvement because the reference is not a ceiling: on uniform $m=15$ it reaches $12.49\%$ while self-guided rounds $2$ and $3$ reach $10.70\%$ and $9.42\%$, and the procedure exceeds the reference in every configuration. We retain the experiment because the criterion was specified in advance, but do not use it to assess whether learning is necessary. The relevant comparison is bound quality against compilation cost, in Table~\ref{tab:selfguided}.

\paragraph{An invalid upper-bound slack control.}
An initial slack experiment compared the upper bound against constructions drawn from the same ensemble whose minimum defines that bound. No member of an ensemble can improve on its minimum, so the resulting zero spread followed from the definition of the baseline rather than from evidence that the bound was tight. Appendix~\ref{app:ub} replaces this control with constructions strictly outside the ensemble. Its output is indistinguishable from a genuine tightness result; only the design reveals the difference.

\paragraph{Reduced costs alone.}
The two terms of the score must be on a comparable scale, and pricing the covering constraints into the arc costs is the standard way to achieve it; $h_0$ is already on that scale. The measurement does not support attributing any improvement to reduced costs. With $h=0$, ranking by reduced root distance gives a mean gap of $22.74\%$ against $22.07\%$ for raw root distance, a difference of $0.67$ points ($95\%$ CI $[-1.26,-0.11]$, better on $41$ of $100$ instances). Removing the multipliers from the root-distance term while keeping the cost-to-go gives $16.27\%$ against $16.42\%$, a difference of $0.15$ points ($[-0.42,+0.74]$, better on $47$ of $100$). We retain reduced costs for consistency with the construction of $h_0$ and make no claim that they contribute to bound quality.

\paragraph{Initialization and training-set size.}
Two analyses fixed in the protocol were run on uniform $m=15$ and did not change the method. Starting the search from $\theta=0$ instead of the ridge weights, with the same eight instances, $120$ steps, and five seeds, ends at $10.48\%$ against $10.31\%$ for ridge initialization (seed spread $0.64$ against $0.48$), still $5.94$ points over round~$0$ ($[5.58,6.31]$, $100/100$): ridge initialization is worth under a fifth of a point, and the result does not depend on imitation having been run first. Varying the training set with one optimizer seed gives $10.92\%$ with $4$ instances, $10.15\%$ with $8$, $10.11\%$ with $16$, $10.01\%$ with $24$, and $10.20\%$ with $32$. Eight instances recover most of the gain; from $8$ to $32$ the curve is flat within the seed spread of $0.48$ at this configuration.

\paragraph{Sensitivity to cost-to-go accuracy.}
Adding $10\%$ multiplicative noise removes $3.5$ of the $5.65$ percentage-point improvement the cost-to-go provides; at $30\%$ noise the ranking performs worse than using no cost-to-go (Appendix~\ref{app:ablation}). Moderate errors in the estimated values produce larger changes in the induced ordering, so approximations intended to reduce the cost of $h$ must be evaluated by their effect on ranking and bound quality rather than by prediction error alone.

\section{Which conclusions depend on the relaxation}
\label{app:scope}

Table~\ref{tab:scope} lists, for each claim the paper makes, the assumption it needs. The first two rows are problem-independent by construction: they use only that the merge operator is a relaxation and that the table is indexed coarser than the state. The magnitudes are TSP-D's.

\begin{table}[h]
\centering\small
\caption{Claims and the assumption each depends on.}
\label{tab:scope}
\begin{tabular}{p{0.46\linewidth}p{0.48\linewidth}}
\toprule
Claim & Holds for \\
\midrule
$h(u) \le \min_{x \in X(u)} h^*(x)$: a merged node's value bounds the true cost-to-go of every state it stands for, and can only fall as more states are merged into it & any relaxed decision diagram, any merge operator that is a relaxation \\
Min-aggregation bias: a table indexed coarser than the state takes the minimum over the bucket and is below the mean & any tabular $h$ over a coarser index than the state \\
Multiplier mismatch: a target computed under the source's multipliers misleads a ranking that uses the inference multipliers & Lagrangian relaxed diagrams \\
Width allocation: $h$ acts by moving spare nodes across buckets, not by reordering a bucket's members & compilers that bucket states before merging, with $n_k < W$ \\
Magnitudes (gap points, arcs, seeds, transfer) & TSP-D with the drone-return state and the instance families of Section~6 only \\
Gain of the learned table over $h_0$ & problems whose relaxation leaves room: on the asymmetric TSP at $m=15$, where $h_0$ alone reaches $4.6\%$, the gain is zero (Appendix~\ref{app:tsp}) \\
\bottomrule
\end{tabular}
\end{table}

\section{What the score allocates}
\label{app:alloc}

Section~\ref{sec:ranking-fh} says that $h$, being constant inside a bucket, acts only by moving the spare $W-n_k$ nodes across buckets (Algorithm~\ref{alg:alloc}). We measured how much of the retained set the learned $h$ moves.

On ten test instances per size we compiled with each of the five seeds of the learned policy and, at every layer, re-ran Algorithm~\ref{alg:alloc} on the same candidate set under three alternative scores: root distance, round~$0$, and the ridge policy. $J_k$ is the Jaccard overlap between the set of states kept exact under the learned score and under the alternative; $B_k$ is the fraction of buckets whose number of exact nodes differs. At $W=1024$ every layer up to $m=30$ has spare capacity, since $n_k\le(m+1)^2<W$. Table~\ref{tab:alloc} (Section~\ref{sec:exp-robust}) averages over layers and seeds.

The learned score and root distance agree on a quarter of the exact set at $m=15$ and an eighth at $m=25$, and assign different shares to $29\%$ and $13\%$ of the buckets; agreement with ridge, from which the search starts, is higher. The overlap falls with $m$ as the spare fraction $(W-n_k)/W$ falls, which is a second cause, beside the precompute, of the narrowing in Table~\ref{tab:transfer}. Two regression tests in the released code pin the mechanism: within every bucket the exact nodes are that bucket's lowest-$f_\lambda$ members whatever $h$ is, and raising one bucket's $h$ never increases its exact count and never decreases another's.

\paragraph{Control: shuffled tables.} Any perturbation of the score changes the exact set; the question is whether the gain comes from which buckets are favored. For each of the five seeds we took the learned table and, within each layer, permuted its values across the $(i_c,i_t)$ buckets, three permutations per instance, and compiled with the result (Table~\ref{tab:shuffle}). This destroys the table's information while keeping its distribution of values; it is not a perturbation of the policy, whose robustness to its own settings is Table~\ref{tab:sens}. The shuffled tables move the exact set at least as much as root distance does relative to the learned one ($J_k=0.21$, $0.13$, $0.09$, against $0.26$, $0.17$, $0.13$), and their bound is worse than root distance by $3.6$ to $5.1$ points on every instance for every seed and worse than round~$0$ by $10$ to $11$: a random allocation of the spare nodes starves buckets that need them, so allocation is not neutral, and the same lever that costs ten points when random is the one the learned table pulls the right way. The learned allocation is directed; the overlap statistics above measure its reach, not its value.

\begin{table}[h]
\centering\small
\setlength{\tabcolsep}{4pt}
\caption{Shuffle control: mean gap (per cent) on ten test instances per size at width $1024$, learned rows averaged over five optimizer seeds; levels differ from the $100$-instance means of Table~\ref{tab:transfer}, and the paired differences are the result. Learned table against three within-layer shuffles of its values per instance; $95\%$ intervals; every difference holds on $10/10$ instances for every seed. $J_k$: overlap of the exact sets, shuffled against learned.}
\label{tab:shuffle}
\setlength{\tabcolsep}{3pt}
\begin{tabular}{lrrr}
\toprule
mean gap (\%) & $m{=}15$ & $m{=}20$ & $m{=}25$ \\
\midrule
root distance & 20.27 & 27.45 & 34.08 \\
round~$0$ & 13.93 & 21.56 & 27.64 \\
ridge & 12.27 & 18.12 & 23.49 \\
learned policy, five seeds & 8.03 & 12.22 & 17.98 \\
shuffled within layer & 24.55 & 32.55 & 37.64 \\
\midrule
shuffled $-$ learned, paired & $+16.52$ [14.53, 18.15] & $+20.33$ [18.19, 22.20] & $+19.66$ [18.53, 21.01] \\
shuffled $-$ root distance, paired & $+4.28$ [2.98, 5.78] & $+5.11$ [4.21, 6.02] & $+3.56$ [2.42, 4.76] \\
$J_k$, shuffled vs.\ learned & 0.21 & 0.13 & 0.09 \\
\bottomrule
\end{tabular}
\end{table}

\section{Sensitivity of the optimizer}
\label{app:sensitivity}

Three initializations (ridge, zero, random Gaussian), five step sizes $\sigma_0\in\{0.025,0.05,0.1,0.2,0.4\}$ and four budgets (checkpoints at $60$, $120$, $240$ and $480$ steps), five optimizer seeds each, trained on the paper's eight uniform $m=15$ instances and evaluated on the $100$ test instances (Table~\ref{tab:sens}, Section~\ref{sec:exp-robust}). The $480$-step runs continue the paper's own five runs: their step-$120$ checkpoints are the published policies. Every setting of Table~\ref{tab:sens} beats ridge ($14.68\%$) by at least $4.03$ points, and every row of the full sweep, including the $60$-step checkpoints of the other step sizes, by at least $3.80$, on at least $99$ of $100$ instances. Doubling the step budget changes the seed mean by $0.00$; quadrupling it buys $0.27$ points at twice the seed spread, with three of the five runs spending their last hundred steps in stalled-restart cycles. From the per-step histories of the paper's $19$ training runs, $95\%$ of the final improvement is reached by step $81$ (median; worst $105$) and $99\%$ by step $102$ (worst $112$); the last $20$ steps improve the training objective by a median of $0.05$ points and by exactly zero in $7$ of $19$ runs (Table~\ref{tab:curves}).

\begin{table}[h]
\centering\small
\caption{The full sensitivity sweep, including the $60$-step checkpoints of every setting. Spread and gain as in Table~\ref{tab:sens}; gain over ridge with $95\%$ interval.}
\label{tab:sensfull}
\begin{tabular}{llrrrrrr}
\toprule
Start & $\sigma_0$ & Steps & Seeds & Gap (\%) & Spread & Gain & Wins \\
\midrule
ridge & 0.025 & 60 & 5 & 10.66 & 1.49 & $+4.02$ [+3.74, +4.30] & 100/100 \\
ridge & 0.025 & 120 & 5 & 10.48 & 1.06 & $+4.19$ [+3.89, +4.50] & 100/100 \\
ridge & 0.05 & 60 & 5 & 10.88 & 0.57 & $+3.80$ [+3.52, +4.06] & 100/100 \\
ridge & 0.05 & 120 & 5 & 10.40 & 0.46 & $+4.27$ [+3.96, +4.58] & 100/100 \\
ridge & 0.1 & 60 & 5 & 10.65 & 0.75 & $+4.03$ [+3.74, +4.31] & 100/100 \\
ridge & 0.1 & 120 & 5 & 10.31 & 0.48 & $+4.37$ [+4.05, +4.69] & 100/100 \\
ridge & 0.1 & 240 & 5 & 10.31 & 0.53 & $+4.37$ [+4.05, +4.69] & 100/100 \\
ridge & 0.1 & 480 & 5 & 10.04 & 1.06 & $+4.64$ [+4.28, +4.99] & 99/100 \\
ridge & 0.2 & 60 & 5 & 10.57 & 1.22 & $+4.11$ [+3.77, +4.45] & 99/100 \\
ridge & 0.2 & 120 & 5 & 10.30 & 1.01 & $+4.38$ [+4.04, +4.72] & 99/100 \\
ridge & 0.4 & 60 & 5 & 10.88 & 1.43 & $+3.80$ [+3.45, +4.15] & 99/100 \\
ridge & 0.4 & 120 & 5 & 10.64 & 1.60 & $+4.04$ [+3.67, +4.41] & 99/100 \\
\addlinespace
zero & 0.1 & 60 & 5 & 10.67 & 1.04 & $+4.01$ [+3.70, +4.32] & 100/100 \\
zero & 0.1 & 120 & 5 & 10.48 & 0.64 & $+4.20$ [+3.88, +4.53] & 100/100 \\
\addlinespace
random & 0.1 & 60 & 5 & 10.87 & 1.19 & $+3.81$ [+3.52, +4.10] & 100/100 \\
random & 0.1 & 120 & 5 & 10.37 & 0.77 & $+4.31$ [+4.00, +4.63] & 100/100 \\
\bottomrule
\end{tabular}
\end{table}

\begin{table}[h]
\centering\small
\caption{Learning curves of the $19$ training runs behind the paper's policies: the step by which each run had achieved $90$, $95$ and $99\%$ of its final improvement in the pooled training gap.}
\label{tab:curves}
\begin{tabular}{lrrr}
\toprule
Step at which the run reached & 90\% & 95\% & 99\% \\
\midrule
median over the 19 runs & 59 & 81 & 102 \\
worst run & 96 & 105 & 112 \\
\bottomrule
\end{tabular}
\end{table}

\section{Arcs, seconds and memory}
\label{app:timing}

Every configuration of Table~\ref{tab:transfer}'s cost model was timed in isolation, one compilation plus its Lagrangian bound in its own process, with the width-one precompute of $h_0$ measured separately and added to every method that uses it, on ten test instances per size (Table~\ref{tab:timing}). Seconds per million arcs lie between $1.26$ and $1.58$ across all methods and sizes, and seconds regress on arcs with $R^2=0.99$ at every size. The $f{+}h$ compilers are marginally cheaper per arc than root distance and use about $39$--$44$~MB per million arcs against $47$--$71$, because they carry fewer live states per arc. Arcs are a faithful proxy for time and memory, and reporting them does not favor the policy.

\begin{table}[h]
\centering\scriptsize
\setlength{\tabcolsep}{3.5pt}
\caption{Seconds and peak resident memory per million compiled arcs, uniform, ten test instances per size, each compilation in its own process; peak MB above the parent's baseline.}
\label{tab:timing}
\begin{tabular}{lrrrrrrrrr}
\toprule
 & \multicolumn{3}{c}{$m=15$} & \multicolumn{3}{c}{$m=20$} & \multicolumn{3}{c}{$m=25$} \\
 & s/Marc & MB/Marc & peak MB & s/Marc & MB/Marc & peak MB & s/Marc & MB/Marc & peak MB \\
\midrule
RD@512 & 1.31 & 47 & 64 & 1.34 & 60 & 217 & 1.26 & 62 & 580 \\
RD@1024 & 1.41 & 59 & 146 & 1.47 & 65 & 440 & 1.41 & 65 & 927 \\
RD@2048 & 1.46 & 67 & 300 & 1.43 & 68 & 854 & 1.49 & 67 & 1792 \\
RD@4096 & 1.43 & 71 & 579 & 1.49 & 70 & 1665 & 1.58 & 68 & 3486 \\
round~$0$ & 1.30 & 44 & 133 & 1.32 & 44 & 426 & 1.36 & 39 & 919 \\
ridge & 1.28 & 43 & 129 & 1.32 & 44 & 422 & 1.35 & 39 & 912 \\
learned policy & 1.27 & 43 & 124 & 1.28 & 44 & 415 & 1.35 & 39 & 915 \\
\midrule
$R^2$ of seconds on arcs & \multicolumn{3}{c}{0.993} & \multicolumn{3}{c}{0.992} & \multicolumn{3}{c}{0.993} \\
\bottomrule
\end{tabular}
\end{table}

\section{Bias and merge-group size at \texorpdfstring{$m=8$}{m=8}}
\label{app:biasmeasure}

The submitted version said the bias of Equation~\ref{eq:bias} was proportional to the amount of merging. The inequality gives a direction under refinement of one node, not a rate across nodes, and when measured the rate is not there. At $m=8$ the exact cost-to-go table exists; on $30$ test instances we compiled a wide relaxed diagram ($W=256$) and compared every bucket's table value with the minimum exact cost-to-go over the exact states in that bucket. Table~\ref{tab:biasmeasure} reports Spearman correlations within each layer, so that depth is held fixed, averaged over instances. The relaxation bias is weakly negative in the number of exact states per node (pooled $\rho=-0.16$); the min-aggregation component grows with a bucket's population only in the first three layers, where buckets hold a handful of states, and is negative thereafter. A node-level analysis mapping each exact state to the relaxed node that contains it shows the same sign in every layer and that exact singleton nodes in early layers carry the largest bias of all, which can only be inherited from the relaxed tail below them. What governs a node's bias is how much relaxation lies beneath it, not its own group size. None of the paper's three confirmations of the bias (Sections~\ref{sec:bias-aggregation}--\ref{sec:bias-oracle}) used the withdrawn sentence.

\begin{table}[h]
\centering\small
\caption{Within-layer Spearman correlation at $m=8$, $30$ test instances, wide diagram $W=256$: bucket-level relaxation bias ($\min_x h^*(x) - h$ over the bucket) against exact states per wide node, and min-aggregation bias (mean minus minimum of $h^*$ in the bucket) against bucket population; mean over instances with bootstrap interval, and the number of instances with positive correlation. Layers with constant group size have no correlation.}
\label{tab:biasmeasure}
\begin{tabular}{lrrrr}
\toprule
Layer $k$ & \multicolumn{2}{c}{relaxation bias vs.\ states per node} & \multicolumn{2}{c}{aggregation bias vs.\ bucket population} \\
 & $\rho$ [95\% CI] & $\rho>0$ & $\rho$ [95\% CI] & $\rho>0$ \\
\midrule
0 & -- & -- & -- & -- \\
1 & -- & -- & $+1.00$ [+1.00, +1.00] & 30/30 \\
2 & -- & -- & $+0.98$ [+0.98, +0.98] & 30/30 \\
3 & $-0.29$ [-0.37, -0.21] & 2/30 & $+0.38$ [+0.33, +0.43] & 30/30 \\
4 & $-0.13$ [-0.18, -0.08] & 7/30 & $-0.21$ [-0.25, -0.17] & 1/30 \\
5 & $-0.17$ [-0.22, -0.12] & 3/30 & $-0.23$ [-0.28, -0.18] & 3/30 \\
6 & $-0.04$ [-0.10, +0.02] & 13/30 & $-0.30$ [-0.35, -0.25] & 1/30 \\
7 & -- & -- & $-0.31$ [-0.34, -0.28] & 0/30 \\
8 & -- & -- & $+0.01$ [-0.04, +0.05] & 14/30 \\
\midrule
pooled & $-0.16$ [-0.19, -0.12] & 25/120 & $+0.16$ [+0.10, +0.23] & 109/240 \\
\bottomrule
\end{tabular}
\end{table}

\section{A second problem: the asymmetric TSP}
\label{app:tsp}

Setting every customer drone-ineligible turns a TSP-D instance into the asymmetric TSP on the same truck matrix: the compiler generates no drone arcs, the position index collapses to $i_t=i_c$, and the diagram enumerates exactly the truck tours (on $30$ instances at $m=8$ the exact diagram's optimum equals the Held--Karp optimum to six decimals). We ran the paper's pipeline unchanged on this family at $m=15$: upper bounds, imitation targets and ridge fit on the same eight training seeds, five optimizer seeds from each initialization, evaluation on the $100$ test seeds (Table~\ref{tab:tsp}).

Three things carry over and one does not. The bias carries over, more sharply: the ridge fit to the wide relaxation's table is worse than the width-one table it was meant to improve on $99$ of $100$ instances. The construction carries over: $h_0$ alone beats root distance by $1.89$ points at equal width and by $0.97$ against root distance at twice the width and $1.4$ times the arcs. The initialization result carries over: started from the ridge fit, the learned policy recovers $0.52$ of the $1.41$ the fit lost and stops; started from zero, four of five runs accept no step in $120$ and return $h_0$ exactly, the fifth moves and loses $0.15$. What does not carry over is the gain of the learned table over $h_0$: it is zero here. The relaxation is already tight ($h_0$ reaches $4.6\%$ and closes nine instances exactly) and the layer has $m+1$ buckets rather than $(m+1)^2$, so the allocation lever of Section~\ref{sec:exp-robust} has little to move. Across the configurations we have, the learned gain over round~$0$ tracks the room the relaxation leaves: $6.1$, $8.3$, $8.8$, $8.1$ and $8.1$ points at round-$0$ gaps of $16.4$, $22.1$, $27.7$, $36.3$ and $42.5\%$ on TSP-D, and $0$ at $4.6\%$ here. The learned correction is a method for relaxations that leave room; the scope table records this.

\begin{table}[h]
\centering\small
\caption{The paper's pipeline on the asymmetric TSP (uniform instances with the drone disabled), $m=15$, width $1024$, $100$ test instances; paired differences against round~$0$ with $95\%$ intervals and instances on which the row is better.}
\label{tab:tsp}
\begin{tabular}{lrrr}
\toprule
asymmetric TSP, $m{=}15$, $W{=}1024$ & gap (\%) & vs.\ round~$0$ & wins \\
\midrule
root distance, $W{=}1024$ & 6.48 & $-1.89$ [$-2.27$, $-1.50$] & 14/100 \\
root distance, $W{=}2048$ ($1.4\times$ the $f{+}h$ arcs) & 5.59 & $-0.97$ [$-1.39$, $-0.52$] & 22/100 \\
ridge imitation & 6.00 & $-1.41$ [$-1.56$, $-1.26$] & 0/100 \\
learned policy, ridge initialization, five seeds & 5.48 & $-0.89$ [$-1.01$, $-0.77$] & 6/100 \\
learned policy, zero initialization, five seeds & 4.62 & $-0.03$ [$-0.04$, $-0.02$] & 25/100 \\
round~$0$ ($h_0$ alone) & 4.59 & --- & --- \\
\bottomrule
\end{tabular}
\end{table}

\section{Supplementary figures and tables}
\label{app:supp}

\begin{table}[h]
\centering
\small
\caption{Round~$0$ against root distance at matched arcs, uniform family, $100$ instances per row; positive favors round~$0$. Every instance is bracketed by the ladder.}
\label{tab:fh}
\footnotesize
\begin{tabular}{llrlrr}
\toprule
size & width & gain (points) & 95\% CI & wins & no bracket \\
\midrule
$m = 15$ & $1024$ & $+4.49$ & $[+3.87,\ +5.10]$ & $92/100$ & $0$ \\
$m = 15$ & $2048$ & $+4.70$ & $[+4.12,\ +5.26]$ & $91/100$ & $0$ \\
$m = 20$ & $1024$ & $+3.87$ & $[+3.35,\ +4.40]$ & $90/100$ & $0$ \\
$m = 20$ & $2048$ & $+4.51$ & $[+3.95,\ +5.07]$ & $92/100$ & $0$ \\
$m = 25$ & $1024$ & $+3.09$ & $[+2.63,\ +3.55]$ & $92/100$ & $0$ \\
\bottomrule
\end{tabular}
\end{table}

\begin{table}[h]
\centering
\small
\caption{The distribution of \citet{tang2024dual}, $10$ instances per configuration, mean gap in per cent; the learned row is the per-instance mean over the five optimizer seeds of the policy trained on our uniform family at $m=25$, a different generator and size. All rows are compiled at requested width $1024$ except the root-distance ladder and the ng row, whose fourfold bucket floor ($900$ at $14$ customers, $1600$ at $19$) is allowed to exceed the cap and is charged in arcs. \emph{RD at matched arcs} interpolates the ladder ($512$--$8192$) at the learned policy's arc cost; \emph{RD@8192} is the widest rung, with its own cost as a multiple of the learned policy's. Paired $95\%$ intervals for the learned policy's gain, by column: over round~$0$ $[4.99,6.34]$, $[2.34,4.06]$, $[7.76,10.75]$, $[3.40,6.74]$; over ridge $[3.07,4.30]$, $[1.76,3.45]$, $[4.49,6.78]$, $[1.13,4.17]$; over ng-route $[4.47,7.06]$, $[0.12,4.42]$, $[8.28,12.85]$, $[-2.41,5.15]$; over RD@8192 $[0.30,2.98]$, $[-0.96,2.35]$, $[0.69,3.69]$, $[-3.01,1.31]$. Per-seed means of the learned policy: $10.11$--$11.97$, $7.51$--$10.02$, $16.65$--$17.55$, $16.28$--$17.61$.}
\label{tab:published}
\footnotesize
\begin{tabular}{lrrrr}
\toprule
& \multicolumn{2}{c}{$14$ customers ($15$ locations)} & \multicolumn{2}{c}{$19$ customers ($20$ locations)} \\
\cmidrule(lr){2-3}\cmidrule(lr){4-5}
& $\alpha{=}2$ & $\alpha{=}4$ & $\alpha{=}2$ & $\alpha{=}4$ \\
\midrule
RD@1024                  & $25.21$ & $18.12$ & $31.44$ & $24.13$ \\
RD at matched arcs       & $24.46$ & $17.52$ & $29.71$ & $22.97$ \\
round~$0$                & $16.69$ & $11.55$ & $26.47$ & $21.69$ \\
ng-route memory $2$, $f+h$& $16.71$ & $10.67$ & $27.70$ & $18.19$ \\
ridge (imitation)        & $14.73$ & $10.88$ & $22.84$ & $19.23$ \\
\textbf{learned, frozen, five seeds} & $\mathbf{11.03}$ & $\mathbf{8.34}$ & $\mathbf{17.17}$ & $\mathbf{16.72}$ \\
\midrule
RD@8192                  & $12.67$ & $9.12$ & $19.29$ & $15.92$ \\
\;\;its own arc cost    & $5.1\times$ & $5.2\times$ & $5.0\times$ & $4.9\times$\\
\bottomrule
\end{tabular}
\end{table}

\begin{table}[h]
\centering
\small
\caption{Self-guided $f{+}h$ against the learned policy, uniform $m=15$, $W=1024$, $100$ instances. Arcs are cumulative and include the precompute. The reference row is not a method: its source diagram is not charged. The learned row is the mean over five optimizer seeds of the policy trained at $m=15$ (best seed $10.11\%$).}
\label{tab:selfguided}
\footnotesize
\begin{tabular}{lrr}
\toprule
& mean gap & mean arcs \\
\midrule
root distance, $W=1024$            & $22.07\%$ & $2.47$M \\
round~$0$                          & $16.42\%$ & $3.05$M \\
$f+h$, $h$ from $W=256$, charged   & $15.15\%$ & $3.78$M \\
$f+h$, $h$ from $W=512$, charged   & $13.05\%$ & $4.34$M \\
self-guided, round $1$             & $12.64\%$ & $5.35$M \\
self-guided, round $2$             & $10.70\%$ & $7.64$M \\
self-guided, round $3$             & $9.42\%$  & $9.90$M \\
\midrule
\emph{reference, cost not charged} & $12.49\%$ & $3.02$M \\
\midrule
learned policy, mean of $5$ seeds   & $\mathbf{10.31\%}$ & $\mathbf{2.88}$M \\
\bottomrule
\end{tabular}
\end{table}

\begin{figure}[h]
\centering
\includegraphics[width=\textwidth]{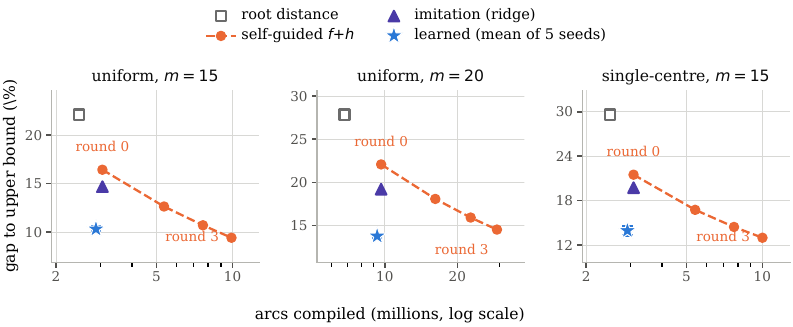}
\caption{The cost--accuracy frontier on our own families, gap against cumulative arcs on a log axis. Self-guided $f{+}h$ (Section~\ref{sec:exp-baselines}) is a curve from round~$0$ to round~$3$; root distance and imitation are single points. The star is the learned policy trained at $m=15$, averaged over its five optimizer seeds, with a bar from the best to the worst seed. Table~\ref{tab:selfguided} gives the uniform $m=15$ values.}
\label{fig:frontier}
\end{figure}

\begin{figure}[h]
\centering
\includegraphics[width=0.85\textwidth]{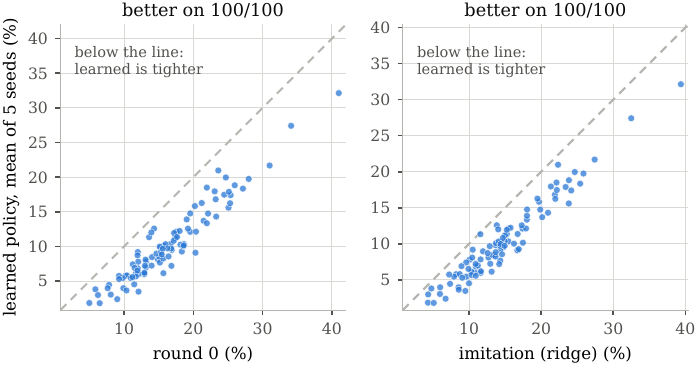}
\caption{Per-instance paired comparison on uniform $m=15$, $100$ test instances, for the learned policy averaged over its five optimizer seeds, as in Table~\ref{tab:transfer}. \captiona~Learned policy against round~$0$. \captionb~Learned policy against ridge imitation. Every point lies below the diagonal: the margins of Section~\ref{sec:exp-direct} are not averages over a few large wins.}
\label{fig:paired}
\end{figure}

\begin{figure}[h]
\centering
\includegraphics[width=1.0\textwidth]{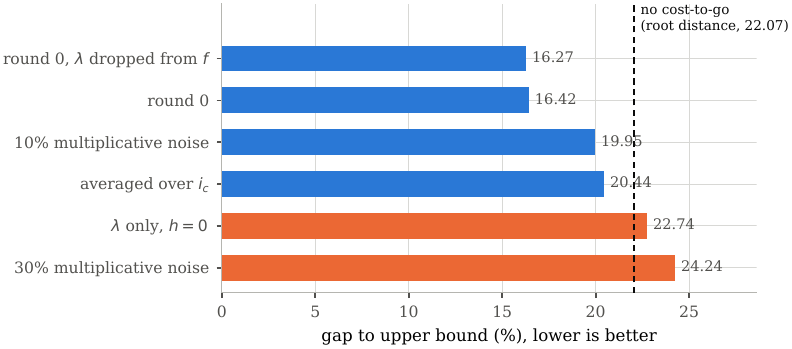}
\caption{The cost-to-go ablation of Appendix~\ref{app:ablation}, uniform $m=15$, $100$ instances. The dashed line is ranking with no cost-to-go; $30\%$ multiplicative noise and the multipliers alone both fall past it.}
\label{fig:ablation}
\end{figure}

\end{document}

%% file: math_commands.tex
\usepackage{amsmath,amsfonts,bm}

\newcommand{\captiona}{{\em (a)}}
\newcommand{\captionb}{{\em (b)}}
\newcommand{\captionc}{{\em (c)}}

\def\eqref#1{equation~\ref{#1}}

\def\1{\bm{1}}

\DeclareMathAlphabet{\mathsfit}{\encodingdefault}{\sfdefault}{m}{sl}
\SetMathAlphabet{\mathsfit}{bold}{\encodingdefault}{\sfdefault}{bx}{n}

